\pdfoutput=1
\documentclass[11pt]{article}

\usepackage[margin=1.1in]{geometry}
\usepackage[T1]{fontenc}
\usepackage{amsmath,amsthm}
\usepackage{lmodern}                   % Latin Modern text, Computer Modern mathematics
\usepackage{amssymb}
\usepackage{booktabs}
\usepackage{array}
\usepackage{url}
\usepackage{xcolor}
\usepackage[expansion=false]{microtype}
\usepackage[colorlinks=true,linkcolor=black,citecolor=blue,urlcolor=blue]{hyperref}
\usepackage{bookmark}
\let\plainparagraph\paragraph
\renewcommand{\paragraph}[1]{\plainparagraph[#1]{\boldmath #1}}
\hypersetup{
  pdftitle={Improving the stepping-up lemma for hypergraph Ramsey numbers, with proofs verified in Lean},
  pdfauthor={Christian Lysenst{\o}en},
}

\newtheorem*{thmA}{Theorem A}
\newtheorem*{thmB}{Theorem B}
\newtheorem*{thmC}{Theorem C}
\newtheorem*{thmD}{Theorem D}
\newtheorem{lemma}{Lemma}[section]
\newtheorem{corollary}[lemma]{Corollary}
\newtheorem{proposition}[lemma]{Proposition}
\theoremstyle{remark}
\newtheorem{remark}[lemma]{Remark}

\DeclareUrlCommand\lean{\urlstyle{tt}}
\makeatletter
\g@addto@macro\UrlBreaks{\do\_}
\makeatother

\newcommand{\N}{\mathbb{N}}
\newcommand{\cube}{Q_X}
\newcommand{\lev}{\Lambda}
\DeclareMathOperator{\rank}{rank}
\DeclareMathOperator{\gap}{gap}
\newcommand{\arrownot}{\nrightarrow}

\title{\bfseries Improving the stepping-up lemma for hypergraph\\ Ramsey numbers, with proofs verified in Lean}

\author{Christian Lysenst{\o}en\\[4pt]
\small University of Inland Norway\\[2pt]
\small\texttt{christian@lysenstoen.net}}

\date{November 2026}

\begin{document}
\maketitle

\section*{Abstract}
The stepping-up lemma of Erd\H{o}s and Hajnal turns a colouring of the
$k$-subsets of an $N$-set into a colouring of the $(k+1)$-subsets of a
$2^N$-set. We give versions that keep the palette and accept every input
colouring. At $k=4$, Theorem~A raises two sizes by two and the others by
one; in particular $R(s+2,t+2;5)>2^{R(s,t;4)-1}$ for all $s,t\ge4$, where
Theorem~4 of Conlon, Fox and Sudakov gives $(s+3,t+3)$. At odd $k\ge5$ we
show $R(k+2,\,2n+k-2\lceil\log_2(k+1)\rceil;\,k+1)>2^{R(k+1,n;k)-1}$ for
all $n\ge k+1$, and the second size is sharp for the colouring we use; at
$k=5$ it is $2n-1$, where the published transfers of Mubayi and Suk give
$6n$ and $12n$. From published colourings, our sizes for the two-input step of He, Nie, Wigderson and Yu at $k=3$ give
$R(8,8;4)>2^{37}$, and Theorem~A
gives $R(7,7;5)>2^{48}$ and $R(7,8;5)>2^{200}$; from a new colouring of the
$4$-subsets of the projective line over $\mathbb{F}_{857}$, which shows
$R(5,7;4)\ge859$, it gives $R(7,9;5)>2^{858}$. These four bounds exceed
those given by the ordered-path theorem of Moshkovitz and Shapira, and to
our knowledge they are the best known lower bounds for these numbers. With
two colours we
also obtain $(+1,+2)$ at every $k\ge5$
once the sizes pass explicit floors, against $(+2,+2)$ at odd $k$ and $(+3,+3)$ at even $k$ from
Conlon, Fox and Sudakov, and
$R(k+2,n+2;k+1)>2^{R(k+1,n;k)-1}$ at every $k\ge7$ once
$n\ge\max(k+1,2^{k-3}-1)$. As in the colouring of Jartoux, Keller,
Smorodinsky and Yuditsky, every \emph{caterpillar} takes the input colour of its set of splitting levels; where they
use one to three new colours, we colour the other sets with original
colours. Theorems~A--D and the step
with two input colourings are formalized in Lean~4 with Mathlib. A new colouring of the triples of
$\mathbb{Z}_{100}$ shows $R(5,5;3)\ge101$. The formal proofs, the two
colourings and programs that check them accompany the paper.

\medskip
\noindent\textbf{Keywords:} hypergraph Ramsey numbers; stepping-up lemma;
lower bounds; caterpillars; formal verification; Lean.\\
\textbf{MSC 2020:} 05D10; 05C55; 05C65; 68V20.

\section{Introduction}\label{sec:intro}

For integers $k\ge 2$ and $n_1,\dots,n_l\ge 1$ we write
$N\arrownot(n_1,\dots,n_l)^k$ if the $k$-subsets of an $N$-set can be
coloured with colours $1,\dots,l$ so that, for every $i$, no $n_i$-subset
has all of its $k$-subsets in colour $i$. The \emph{hypergraph Ramsey
number} $R(n_1,\dots,n_l;k)$ is the least $N$ for which this fails, so
$N\arrownot(n_1,\dots,n_l)^k$ says $R(n_1,\dots,n_l;k)\ge N+1$. We write
$r_k(s,n)=R(s,n;k)$ and $r_k(n)=r_k(n,n)$; for $l$ colours,
$R_l(n;k)=R(n,\dots,n;k)$, and $N\arrownot(n)^k_l$ means
$N\arrownot(n,\dots,n)^k$ with $l$ entries.

The stepping-up lemma of Erd\H{o}s and Hajnal, which goes back
to~\cite[Lemma~6]{EHR65} (see also~\cite{EHMR84,GRS90}), passes from
uniformity $k$ to $k+1$ at the
price of one exponential: for $k\ge 3$, $N\arrownot(n)^k_l$ implies
$2^N\arrownot(2n+k-4)^{k+1}_l$; we quote the form in
\cite[Theorem~1]{CFS13}. Iterated, it gives the tower-type lower bounds for
hypergraph Ramsey numbers. Conlon, Fox and Sudakov \cite[Theorem~4]{CFS13}
replaced the increase $n\mapsto 2n+k-4$ by an additive constant: for $k\ge
4$ and $N\arrownot(n_1,\dots,n_l)^k$,
\begin{enumerate}
\item[(1)] $2^N\arrownot(n_1+3,\,n_2+3,\,n_3+1,\dots,n_l+1)^{k+1}$;
\item[(2)] if $k$ is odd, $2^N\arrownot(n_1+2,\,n_2+2,\,n_3+1,\dots,n_l+1)^{k+1}$;
\item[(3)] if $l\ge 3$, $2^N\arrownot(n_1+2,\,n_2+2,\,n_3+2,\,n_4+1,\dots,n_l+1)^{k+1}$,
\end{enumerate}
where the colours may be relabelled; the diagonal form is
\cite[Theorem~3]{CFS13}. These steps keep the palette, and each is a
\emph{lemma}: it accepts every input colouring. The colours that receive
$+2$ are those used by a proper colouring of an auxiliary graph $G_k$
\cite[Lemma~1]{CFS13}, and $G_k$ is bipartite exactly when $k$ is odd; so
with two colours and even $k$ the lemma gives $+3$.

\paragraph{Steps that add colours.} If the palette may grow, every size can
grow by exactly one. In the form quoted by Jartoux, Keller, Smorodinsky and
Yuditsky \cite[(9) and (10)]{JKSY}, Erd\H{o}s, Hajnal, M\'at\'e and Rado
\cite[Lemma~24.1]{EHMR84} proved that, for $k\ge3$, $N\arrownot(n)^k_l$
implies $2^N\arrownot(n+1)^{k+1}_{l'}$ with $l'=l+2^k+2^{k-1}-4$, and the
argument of Axenovich, Gy\'arf\'as, Liu and Mubayi~\cite{AGLM} gives this
for $k\ge2$ with $l'=2l+2k-4$. Jartoux, Keller, Smorodinsky and Yuditsky
\cite[Theorem~1.2]{JKSY} showed that at most three new colours suffice: for
$k\ge 3$ and $n_i\ge k+1$, $N\arrownot(n_1,\dots,n_l)^k$ implies
$2^N\arrownot(n_1+1,\dots,n_l+1,k+2,\dots,k+2)^{k+1}$, with one, two or
three new colours, each of threshold $k+2$. Their colouring is the starting
point of this paper. It gives each \emph{caterpillar}, a set of points of
the cube whose split tree has a single point on one side of every split,
the input colour of its set of splitting levels, and it colours every other
set by its \emph{type}, the sizes of the two sides at its first split with
at least two points on each side, using the new colours and the original
colours $0$ and $1$ \cite[pp.~6--7]{JKSY}. With the palette fixed, two
colours and even $k$, the only increase by two on both colours that we
found in the papers we read is \cite[Observation~2.7]{JKSY}, at $k=2$ and
size $3$: $N\arrownot(3)^2_l$ implies $2^N\arrownot(5)^3_l$.

\paragraph{Transfers near $k+1$.} Near the smallest sizes, Mubayi and Suk
proved transfers that keep one colour at exactly $k+1$ and the palette
fixed. Here and below, $k$ always denotes the uniformity of the given
colouring, and we restate the cited results in this indexing. For $k\ge4$
and $m$ sufficiently large, $N\arrownot(k+1,m)^k$ implies
$2^N\arrownot(k+2,6m)^{k+1}$ \cite[Lemma~2.5]{MS15b} (on $2^N$ points, by
its proof); for $k\ge 4$,
$N\arrownot(n_a,n_b)^k$ with $n_a\ge k+1$ and $n_b\ge n_a+1$ implies
$2^N\arrownot(n_a+1,\,2(k+1)n_b)^{k+1}$ \cite[Lemma~2.1]{MS17}; and for
$k\ge5$, $N\arrownot(k+1,n)^k$ implies $2^N\arrownot(k+2,2(k+1)n)^{k+1}$,
which is \cite[Theorem~7]{MS16} in the case where their family $H_t$
consists of the complete $(k+1)$-graph on $k+2$ vertices. At $k=3$,
\cite[Theorem~2.4]{MS15b} gives
$r_4(5,n)>2^{r_3(4,\lfloor(\log_2 n)/2\rfloor)-1}$ for $n$ sufficiently
large, which amounts to the transfer from $(4,t)^3$ to $(5,4^t)^4$. We call
the second size the \emph{price} of moving the first colour by only one.
With the palette fixed, every published price that we know is linear in the
input size (or, at $k=3$, exponential); with one to three new colours,
\cite[Theorem~1.2]{JKSY} gives the price $n+1$. These transfers underlie
the tower-type bounds for $r_k(k+1,n)$ \cite[Corollary~1.3]{MS17}. On the
diagonal near $k+1$, estimating $r_k(k+1,k+1)$ is a problem of Fox,
recorded as \cite[Problem~1.1]{BDHLW}; Pudl\'ak, R\"odl and
Wesley~\cite{PRW} and Bai, Du, Hu, Liu and Wang~\cite{BDHLW} proved
tower-type lower bounds by constructions from proper colourings of shift
graphs, in the line of Duffus, Lefmann and R\"odl~\cite{DLR}.

\paragraph{Our results.} We keep the caterpillar rule of~\cite{JKSY} and
replace its new colours by rules that use only the original colours. As
in~\cite{CFS13,JKSY}, all our colourings live on the cube $\{0,1\}^X$ for a
linearly ordered set $X$ with $|X|=N$ (Section~\ref{sec:notation}). Each
gives every caterpillar the input colour of its set of levels, as
in~\cite{JKSY}, and gives every other set an original colour, chosen by one
of the following statistics of its split tree: the parity of the number of
points on one side of the top split (Theorem~A); the sizes of the two sides
of the top split (Theorems~B(iii), B(iv), D(ii) and D(iii)); whether the set
is a \emph{near-caterpillar}, that is, a caterpillar after the removal of
one point (Theorems~B(ii), B(iii) and B(iv)); the parity of its \emph{gap},
the number of points by which it exceeds a largest caterpillar inside it
(Theorem~B(i)); or its \emph{rank}, the size of such a largest caterpillar
(Theorems~C, D(i) and D(iv)). The rules that look at the sides of the top
split are close to the type rule of~\cite{JKSY}, which looks at the sides of
the first split with at least two points on each side. At odd $k$, the
colouring of Theorem~D(ii) is that of \cite[Theorem~1.2]{JKSY} with its new
colours merged into $b$; what we add there is the bound for $b$, which is
sharp for this colouring (Remark~\ref{rem:Diisharp}). The colourings of
Theorems~A--C and of Theorems~D(i), D(iii) and D(iv) are not merges of that
of~\cite{JKSY}: each gives different colours to two sets of the same type
(Section~\ref{sec:related}). For example, in the cube
$\{0,1\}^3$, with points read as binary numbers, the $5$-sets
$\{0,1,2,3,4\}$ and $\{0,4,5,6,7\}$ both have type $(2,2)$, and Theorem~A
gives them different colours. Near-caterpillars, the parity of the gap and
the rank do not occur as colour classes in the papers we read; the nearest
is a step in a proof, \cite[Observation~2.5(2)]{JKSY}. What is new here is
the use of these rules, in the original colours only, together with the
analysis of their size thresholds and the formal proofs.
Table~\ref{tab:main} lists the steps
that move every colour by one or two above size floors; Theorem~D and
Table~\ref{tab:price} give the transfers that keep one colour at exactly
$k+1$.

\begin{table}[t]
\centering\footnotesize
\setlength{\tabcolsep}{4pt}
\begin{tabular}{@{}lll>{\raggedright\arraybackslash}p{4.7cm}>{\raggedright\arraybackslash}p{4.6cm}@{}}
\toprule
& $k$ & colours & hypotheses on the sizes & sizes at uniformity $k+1$\\
\midrule
\multicolumn{5}{@{}l}{\emph{Palette fixed: this paper}}\\
Thm A & $4$ & any & every $s_i\ge 4$ & $s_a+2$, $s_b+2$, $s_i+1$\\
Thm B(i) & $\ge5$ & two & $s_a\ge 2k$, $s_b\ge 2k-1$ & $s_a+1$, $s_b+2$\\
Thm B(ii) & $\ge5$ & any & $s_a\ge 2^{k-2}$ & $s_a+1$, $s_b+2$, $s_i+1$\\
Thm B(iii) & $\ge7$ & any & $s_a\ge 4k-2w-10$, $s_b\ge k+w-3$ for some $w$ with $3\le w\le (k-1)/2$ & $s_a+1$, $s_b+2$, $s_i+1$\\
Thm B(iv) & $\ge5$ & $\ge3$ & $s_a\ge 2k-2$, $s_c\ge 2k-4$ & $s_a+1$, $s_b+2$, $s_c+1$, $s_i+1$\\
Thm C & $6$ & any & every $s_i\ge 8$ & $s_a+1$, $s_b+2$, $s_i+1$\\
\midrule
\multicolumn{5}{@{}l}{\emph{Palette fixed: published}}\\
\cite[Thm.~4]{CFS13} & $\ge4$ & any & none & $+3,+3,+1,\dots$; $+2,+2,+1,\dots$ if $k$ is odd; $+2,+2,+2,+1,\dots$ if $l\ge 3$\\
\cite[Obs.~2.7]{JKSY} & $2$ & any & every $s_i=3$ & $5$\\
\midrule
\multicolumn{5}{@{}l}{\emph{New colours added: published}}\\
\cite[Thm.~1.2]{JKSY} & $\ge3$ & $l\to l+\eta$, $1\le\eta\le3$ & every $s_i\ge k+1$ & $s_i+1$; $k+2$ for each new colour\\
\cite{AGLM} & $\ge2$ & $l\to 2l+2k-4$ & diagonal, size $s$ & $s+1$\\
\cite[L.~24.1]{EHMR84} & $\ge3$ & $l\to l+2^k+2^{k-1}-4$ & diagonal, size $s$ & $s+1$\\
\bottomrule
\end{tabular}
\caption{Steps $N\arrownot(s_i)^k\Rightarrow 2^N\arrownot(s'_i)^{k+1}$
with additive increases. The letters $a,b,c$ name distinct colours and $i$
runs over the remaining ones; in rows B(ii)--B(iv) every $s_i\ge k$ is also
assumed. Each row of this paper is the part of a theorem in which no floor
is active; the theorems themselves (Section~\ref{sec:results}) also hold
below the floors, which they write as maxima. The steps of the last block add
colours and are not comparable with ours; the rows for \cite{AGLM} and
\cite{EHMR84} are in the form quoted in~\cite{JKSY}.}
\label{tab:main}
\end{table}

So, with the palette fixed and two colours, we obtain $(+2,+2)$ at $k=4$
for all sizes at least $4$, and $(+1,+2)$ at every $k\ge5$ once the sizes
pass explicit
floors (both sizes at least $8$ for $k=5$ and $k=6$, $12$ for $k=7$, $16$
for $k=8$ and $2k$ for $k\ge 9$; Corollary~\ref{cor:floors}), against the
$(+3,+3)$ at even $k$ and $(+2,+2)$ at odd $k$ of \cite[Theorem~4]{CFS13}.
For the transfers, Theorem~D(ii) gives the price
$2n+k-2\lceil\log_2(k+1)\rceil$ at every odd $k\ge5$, that is, $2n-1$ at
$k=5$ and $2n+1$ at $k=7$ and $k=9$, and this price is sharp for its
colouring (Remark~\ref{rem:Diisharp}); Theorem~D(i) gives the price $n+2$
at every $k\ge7$ once $n\ge\max(k+1,\,2^{k-3}-1)$. At $k=5,\dots,8$ and at
every odd $k$, our prices are smaller, for all $n\ge k+1$, than the $6n$ of
\cite[Lemma~2.5]{MS15b} and the $2(k+1)n$ of \cite[Lemma~2.1]{MS17} and
\cite[Theorem~7]{MS16} (Corollary~\ref{cor:price}). The colouring
of~\cite{JKSY} with its new colours merged gives $2^{n-1}+1$ at $k=3$ and
$k=4$ (Remarks~\ref{rem:k3} and~\ref{rem:fallback}); at $k=3$ this is
smaller than the $4^n$ of \cite[Theorem~2.4]{MS15b}, and at $k=4$ smaller
than the $10n$ of \cite[Lemma~2.1]{MS17} for $n\le7$. The linear prices
themselves are due to Mubayi and Suk. Neither kind of step in
Table~\ref{tab:main} implies the other: ours never gives $+1$ on every
colour, and the steps that do need extra colours.

\paragraph{Explicit bounds.} At $k=3$, the classical step colours the
$4$-sets of the cube whose $\delta$'s increase (Remark~\ref{rem:delta}),
and those whose $\delta$'s decrease, by the same input colouring of their
levels. He, Nie, Wigderson and Yu \cite[Definition~2.6]{HNWY} allow a
different input colouring for each direction, and Proposition~\ref{prop:two}
bounds both colours of this step: inputs that avoid $(s,t)$ and $(s',t')$
give \mbox{$(s+s'-1,\,t+t'-1)$}. From a published colouring and its colour swap it gives
$R(8,8;4)>2^{37}$, and with Remark~\ref{rem:k3} we also obtain
$R(6,9;4)>2^{37}$, $R(5,17;4)>2^{37}$ and $R(7,9;4)>2^{70}$ (Corollary~\ref{cor:unif4}).
Applied to published colourings, Theorem~A gives $R(7,7;5)>2^{48}$ and
$R(7,8;5)>2^{200}$. Applied to a colouring of the $4$-subsets of the
projective line over $\mathbb{F}_{857}$ that is invariant under
$\mathrm{PGL}(2,857)$ and shows $R(5,7;4)\ge859$
(Proposition~\ref{prop:858}), it gives $R(7,9;5)>2^{858}$. These bounds
exceed those given by the
ordered-path theorem of Moshkovitz and Shapira~\cite{MoSh14} and Milans,
Stolee and West~\cite{MSW15}, and to our knowledge they are the best known
lower bounds for these numbers. From the same inputs,
\cite[Theorem~4]{CFS13} gives the bounds of Theorem~A for $R(8,8;5)$,
$R(8,9;5)$ and $R(8,10;5)$ (Section~\ref{sec:consequences}).
Section~\ref{sec:colourings} also gives a colouring of the triples of
$\mathbb{Z}_{100}$ that shows $R(5,5;3)\ge101$
(Proposition~\ref{prop:c100}).

\paragraph{What does not change.} Every step goes from $N$ to $2^N$, as in
all stepping-up lemmas, so the tower heights of the resulting bounds do not
change, and nothing here bears on $r_k(k+1,k+1)$.

\paragraph{Formalization.} Every result of this paper in
Table~\ref{tab:main}, Theorem~D, Proposition~\ref{prop:two} and
Remarks~\ref{rem:mixed}, \ref{rem:k3} and~\ref{rem:fallback} is a theorem
of Lean~4~\cite{lean4}
with Mathlib~\cite{mathlib}, and so is the sharpness example of
Remark~\ref{rem:Diisharp}. Each of these theorems is stated for every finite
linear order $X$ (the sharpness example for $X=\{0,\dots,n-2\}$) and, unless
two colours are fixed, for every type of colours, and each
depends only on the standard axioms. The Lean files are ancillary files of
this paper (Section~\ref{sec:formal}); with the colourings of
Section~\ref{sec:colourings} and their checkers, they are also at
\url{https://github.com/Chrislysen/stepping-up-ramsey}. Sections~\ref{sec:proofs},
\ref{sec:proofsD} and~\ref{sec:unif4} give complete proofs in ordinary
mathematical language; the corollaries are derived by hand. The two
colourings of Section~\ref{sec:colourings} are checked by computer and are
not formalized.

\paragraph{How the results were found.} Theorems~A, B and~C, parts (i),
(iii) and~(iv) of Theorem~D and the sizes of Proposition~\ref{prop:two} were found, and
their Lean proofs written, by Solon, an autonomous research system built by
the author that uses the language models Claude (Anthropic) and Codex
(OpenAI). It was given the problems and the published results to beat
and, in later rounds, its own earlier theorems and Lean proofs; the author
supplied no statement or proof.

\paragraph{Novelty.} The caterpillar class, the caterpillar rule and the
basic facts about them that we use (Lemmas~\ref{lem:levels}--\ref{lem:other})
are due to Jartoux, Keller, Smorodinsky and Yuditsky~\cite{JKSY}, and so is
the colouring of Theorem~D(ii), up to merging colours. The colouring of
Proposition~\ref{prop:two}, with two input colourings, is the stepping-up
of He, Nie, Wigderson and Yu \cite[Definition~2.6]{HNWY} from triples to
$4$-sets, and they bound one of its colours linearly in the inputs
\cite[Lemmas~2.8 and~2.9]{HNWY}. What is new in
Proposition~\ref{prop:two} is the pair of sizes $(s+s'-1,\,t+t'-1)$ for
both colours, its formal proof and its application to $R(8,8;4)$. In the
seventeen papers on stepping-up and on lower bounds for hypergraph Ramsey
numbers that we have read
\cite{AGLM,BDHLW,CFGHMSV,CFS13,DHLW-note,DHLW45,FHLL,FLLN,HNWY,JKSY,MS15a,MS15b,MS16,MS17,MSsurvey,MSZ,PRW},
among them the survey of Mubayi and Suk~\cite{MSsurvey}, we have not found
the statements of Theorems~A--D with the palette fixed.
There are two qualifications. Below their floors, some cases of our
theorems follow from published lemmas: at odd $k$, every case of
Theorems~B(i)--B(iv) in which the floor on $a$ is active, and every case of
Theorem~B(iv) in which the floor on $c$ is active, follows from
\cite[Theorem~4(2)]{CFS13}; at even $k$, some such cases follow from
\cite[Theorem~4(1) or~4(3)]{CFS13}; and some cases of Theorems~B(ii)
and~D(i) follow from the linear prices of Mubayi and Suk. None of these
implies a step of ours listed in Table~\ref{tab:main}, where no floor is
active (Section~\ref{sec:related}). And Remark~\ref{rem:k3}, at $k=3$, is a
sharper form of \cite[Theorem~2.4]{MS15b} obtained from the colouring
of~\cite{JKSY} by one merge; we do not claim it as new. We
quote~\cite[Lemma~24.1]{EHMR84} in the form given in~\cite{JKSY}.

\paragraph{Organisation.} Section~\ref{sec:notation} sets up the cube,
caterpillars and rank. Section~\ref{sec:results} states the results.
Section~\ref{sec:lemmas} collects lemmas on the cube,
Section~\ref{sec:proofs} proves Theorems~A, B and~C, and
Section~\ref{sec:proofsD} proves Theorem~D and the remarks.
Section~\ref{sec:consequences} proves Proposition~\ref{prop:two} and derives
explicit and iterated consequences,
Section~\ref{sec:colourings} gives two colourings found by computer search,
Section~\ref{sec:limits} discusses limits and open problems,
Section~\ref{sec:formal} the formalization, and Section~\ref{sec:related}
related work.

\section{Notation}\label{sec:notation}

\paragraph{Colourings and arrows.} For a set $S$ let $\binom{S}{k}$ be the
set of its $k$-subsets. Let $C$ be a set of colours (finite in all
applications) and $s\colon C\to\N$, $i\mapsto s_i$. A colouring
$\chi\colon\binom{S}{k}\to C$ \emph{avoids} $(s_i)_{i\in C}$ if, for every
$i\in C$, every $s_i$-subset of $S$ contains a $k$-subset whose colour is
not $i$. For $s_i\ge k$ this says that no $s_i$-subset of $S$ is
\emph{$i$-monochromatic}, that is, has all of its $k$-subsets in colour
$i$. We write $N\arrownot(s_i)_{i\in C}^k$ if some colouring of
$\binom{[N]}{k}$ avoids $(s_i)_{i\in C}$. Avoidance is monotone: a
colouring that avoids $(s_i)$ avoids $(s'_i)$ whenever $s'_i\ge s_i$ for
every $i$, and its restriction to the $k$-subsets of a subset of $S$ still
avoids $(s_i)$. For finite $C$, the \emph{Ramsey number}
$R((s_i)_{i\in C};k)$ is the least $N$ for which
$N\arrownot(s_i)_{i\in C}^k$ fails; it exists by Ramsey's theorem, and by
the second form of monotonicity, $N\arrownot(s_i)_{i\in C}^k$ holds exactly
when $N<R((s_i)_{i\in C};k)$. For $C=\{1,\dots,l\}$ it is the number
$R(s_1,\dots,s_l;k)$ of the introduction. Every result below has the form ``if $N\arrownot(s_i)_{i\in
C}^k$, then $2^N\arrownot(s'_i)_{i\in C}^{k+1}$'' for explicit sizes
$s'_i$, and the colouring of the $(k+1)$-sets is given explicitly. With
$N=R((s_i)_{i};k)-1$ such a statement gives
$R((s'_i)_{i};k+1)>2^{R((s_i)_{i};k)-1}$.

\paragraph{The cube.} Throughout, $X$ is a finite linearly ordered set and
$\cube=\{0,1\}^X$ is the set of functions $X\to\{0,1\}$, which we call
\emph{points}; so $|\cube|=2^{|X|}$. For distinct points $u,v$ let
$\delta(u,v)=\max\{x\in X: u(x)\ne v(x)\}$. Reading a point as the binary
expansion of an integer, with the elements of $X$ as bit positions,
$\delta(u,v)$ is the most significant bit in which $u$ and $v$ differ, the
\emph{splitting index} of~\cite{JKSY}; this is the ground set
of~\cite{CFS13,JKSY}. For $A\subseteq\cube$ with $|A|\ge 2$, the \emph{top
split} of $A$ is $\delta(A)=\max\{\delta(u,v):u,v\in A,\ u\ne v\}$; it is
the unique $x$ such that the points of $A$ agree above $x$ but not at $x$.
The two \emph{sides} of $A$ are $A^\varepsilon=\{v\in A:
v(\delta(A))=\varepsilon\}$ for $\varepsilon\in\{0,1\}$; both are nonempty.
Splitting the sides again, and so on, gives a binary tree whose leaves are
the points of $A$: the \emph{split tree} of $A$. The \emph{levels} of $A$
form the set $\lev(A)=\{\delta(u,v): u,v\in A,\ u\ne v\}\subseteq X$, which
is the set $\delta(A)$ of~\cite{JKSY}.

Nonempty sets $P,Q\subseteq\cube$ are \emph{opposite at $x$} if the points
of $P\cup Q$ agree above $x$, while the points of $P$ take one value at $x$
and those of $Q$ the other. Then $\delta(P\cup Q)=x$, and $P$ and $Q$ are
the two sides of $P\cup Q$. Any nonempty subsets of the two sides of a set
$K$ are opposite at $\delta(K)$.

\paragraph{Caterpillars.} Caterpillars are due to Jartoux, Keller,
Smorodinsky and Yuditsky \cite[p.~5]{JKSY}: a set $A\subseteq\cube$
is a \emph{caterpillar} if $|A|\le1$, or if one side of $A$ is a single
point and the other side is a caterpillar. Equivalently, every internal node
of the split tree of $A$ has a leaf as a child. A set $B$ is
\emph{balanced} if $|B|\ge2$ and both sides of $B$ have at least two
points. By \cite[Observation~2.2]{JKSY} (Lemma~\ref{lem:cat} below), $A$ is
a caterpillar if and only if no $4$-subset of $A$ is balanced; in
particular, subsets of caterpillars are caterpillars, and sets of at most
three points are caterpillars. Most of the formal proofs use the second
form as the definition.

The following notions are ours. The \emph{rank} of $A$, written
$\rank(A)$, is the largest size of a caterpillar contained in $A$; for
nonempty $A$ it is one more than the height of the split tree of $A$, by
Lemma~\ref{lem:rank}(a) and induction. The \emph{gap} of $A$ is $\gap(A)=|A|-\rank(A)$; so $A$ is a caterpillar exactly
when its gap is $0$. A set $A$ is a \emph{near-caterpillar} if
$A\setminus\{z\}$ is a caterpillar for some point $z$; for nonempty $A$
this means that its gap is at most $1$ (Lemma~\ref{lem:rank}(f)).
Caterpillars are near-caterpillars.

\paragraph{Caterpillar colourings.} Let $\chi$ be a colouring of
$\binom{X}{k}$ with colours in $C$; we extend it arbitrarily to all subsets
of $X$, and only its values on $k$-sets will matter. The colouring
of~\cite{JKSY} gives every caterpillar $A\in\binom{\cube}{k+1}$ the colour
$\chi(\lev(A))$; for such $A$ one has $|\lev(A)|=k$ by
\cite[Observation~2.3]{JKSY} (Lemma~\ref{lem:levels}). We call any colouring
$\psi$ of $\binom{\cube}{k+1}$ with
\[
\psi(A)=\chi(\lev(A))\qquad\text{for every caterpillar } A\in\tbinom{\cube}{k+1}
\]
a \emph{caterpillar colouring over $\chi$}. In~\cite{JKSY} the remaining
$(k+1)$-sets are coloured by their type, partly with new colours; each of
our results specifies instead a rule for them that uses only the colours of
$\chi$ and depends only on the split tree. A set $K\subseteq\cube$ is
\emph{$i$-monochromatic} (for $\psi$) if all of its $(k+1)$-subsets have
colour $i$.

\begin{remark}[$\delta$-sequences]\label{rem:delta}
Order $\cube$ by $u<v$ when $u(\delta(u,v))<v(\delta(u,v))$, list a set $A$
as $v_1<\dots<v_m$, and put $\delta_j=\delta(v_j,v_{j+1})$. This order and
notation are used in Section~\ref{sec:unif4}; Sections~\ref{sec:results}
to~\ref{sec:proofsD} do not depend on this remark, and the facts it states
are not formalized. The sides of $A$ are the intervals $\{v_1,\dots,v_j\}$ and
$\{v_{j+1},\dots,v_m\}$, where $\delta_j$ is the largest $\delta$, and a
short induction shows that $A$ is a caterpillar exactly when its $\delta$'s
fall and then rise: $\delta_1>\dots>\delta_i<\dots<\delta_{m-1}$ for some
$i$. In the description of \cite[p.~5]{JKSY}, the thin sets used
in~\cite{EHMR84,AGLM} are the caterpillars in which every proper left
subtree of the split tree is a leaf. With the side of the smaller points
drawn on the left, these are the sets whose $\delta$'s decrease, and the
sets whose $\delta$'s increase are those in which every proper right subtree
is a leaf. The colourings of~\cite{CFS13,MS15b,MS16,MS17} give the input
colour only to sets whose
$\delta$'s are monotone.
\end{remark}

\section{Results}\label{sec:results}

In every statement below, $C$ is an arbitrary set of colours,
$s\colon C\to\N$, the letters $a$, $b$ and $c$ denote distinct colours of
$C$, and ``every other $i$'' means every colour of $C$ other than those
named. The name in brackets is the Lean theorem that states the result;
the formal statements are described in Section~\ref{sec:formal}. All
comparisons in this section are with the palette fixed.

\begin{thmA}[\lean{stepping_up_four_to_five_additive_palette}]
Let $s_i\ge 4$ for every $i\in C$. If $N\arrownot(s_i)_{i\in C}^4$, then
$2^N\arrownot(s'_i)_{i\in C}^5$, where $s'_a=s_a+2$, $s'_b=s_b+2$ and
$s'_i=s_i+1$ for every other $i$. In particular
$R(s+2,t+2;5)>2^{R(s,t;4)-1}$ for all $s,t\ge 4$.
\end{thmA}

\begin{thmB}
Let $k\ge 5$ and $N\arrownot(s_i)_{i\in C}^k$.
\begin{enumerate}
\item[(i)] {\rm[\lean{parity_stepping_up_from_five}]} If $C=\{a,b\}$ and
$s_a,s_b\ge k+1$, then
$2^N\arrownot\bigl(\max(s_a+1,2k+1),\ \max(s_b+2,2k+1)\bigr)^{k+1}$.
\item[(ii)] {\rm[\lean{near_caterpillar_stepping_up_from_five}]} If
$s_i\ge k$ for every $i$, then $2^N\arrownot(s'_i)^{k+1}$ with
$s'_a=\max(s_a+1,\,2^{k-2}+1)$, $s'_b=s_b+2$ and $s'_i=s_i+1$ for every
other $i$.
\item[(iii)] {\rm[\lean{split_window_stepping_up}]} If $w$ is an integer
with $3\le w$ and $2w+1\le k$, and $s_i\ge k$ for every $i$, then
$2^N\arrownot(s'_i)^{k+1}$ with $s'_a=\max(s_a+1,\,4k-2w-9)$,
$s'_b=\max(s_b+2,\,k+w-1)$ and $s'_i=s_i+1$ for every other $i$.
\item[(iv)] {\rm[\lean{tri_fallback_stepping_up}]} If $s_i\ge k$ for every
$i$, then $2^N\arrownot(s'_i)^{k+1}$ with $s'_a=\max(s_a+1,\,2k-1)$,
$s'_b=s_b+2$, $s'_c=\max(s_c+1,\,2k-3)$ and $s'_i=s_i+1$ for every other
$i$.
\end{enumerate}
\end{thmB}

In (i) the formal statement names the colours $0$ and $1$ of
$\mathrm{Fin}\,2$, with $0$ in the role of $a$. Its hypothesis
$s_a,s_b\ge k+1$ is not used in the proof of Section~\ref{sec:proofs}; we
keep it to match the formal statement. In (iii) the parameter $w$ is called
\texttt{t} in the Lean file.

\begin{thmC}[\lean{six_uniform_small_threshold_step}]
Let $s_i\ge 8$ for every $i\in C$. If $N\arrownot(s_i)_{i\in C}^6$, then
$2^N\arrownot(s'_i)_{i\in C}^7$, where $s'_a=s_a+1$, $s'_b=s_b+2$ and
$s'_i=s_i+1$ for every other $i$.
\end{thmC}

\begin{remark}\label{rem:mixed}
The same conclusion holds under the weaker hypothesis $s_a,s_b\ge 8$ and
$s_i\ge 6$ for every other $i$
[\lean{six_uniform_mixed_small_threshold_step}]; the proof is the same
(see the end of Section~\ref{sec:proofC}).
\end{remark}

\begin{corollary}[two colours]\label{cor:floors}
Let $N\arrownot(s_a,s_b)^k$. Then $2^N\arrownot(s_a+1,s_b+2)^{k+1}$ in each
of the following cases:
$k=5$, $s_a\ge 8$ and $s_b\ge 5$ (Theorem~B(ii));
$k=6$ and $s_a,s_b\ge 8$ (Theorem~C);
$k\ge 7$, $s_a\ge 4k-2w-10$ and $s_b\ge k+w-3$ for some $w$ with $3\le
w\le (k-1)/2$ (Theorem~B(iii));
$k\ge5$, $s_a\ge 2k$ and $s_b\ge 2k-1$ (Theorem~B(i));
$k=7$, $s_a=10$ and $s_b\ge 10$ (Theorem~D(iv) below).
In particular, if $N\arrownot(n,n)^k$ with $n\ge\nu(k)$, where
$\nu(5)=\nu(6)=8$, $\nu(7)=12$, $\nu(8)=16$ and $\nu(k)=2k$ for $k\ge 9$,
then $2^N\arrownot(n+1,n+2)^{k+1}$; the same holds for $k=7$ and $n=10$.
\end{corollary}

\begin{proof}
Each case is the cited statement with its floors inactive, together with
monotonicity of avoidance. For the diagonal, take $w=3$ in
Theorem~B(iii) for $k=7$ ($s_a\ge 12$, $s_b\ge 7$) and $k=8$ ($s_a\ge 16$,
$s_b\ge 8$), and Theorem~B(i) for $k\ge 9$.
\end{proof}

The next results keep one colour at exactly $k+1$.

\begin{thmD}
Let $N\arrownot(s_i)_{i\in C}^k$.
\begin{enumerate}
\item[(i)] {\rm[\lean{rank_gap_stepping_up_sharp_red}]} If $k\ge 7$ and
$s_i\ge k+1$ for every $i$, then $2^N\arrownot(s'_i)^{k+1}$ with
$s'_a=s_a+1$, $s'_b=\max(s_b+2,\,2^{k-3}+1)$ and $s'_i=s_i+1$ for every
other $i$.
\item[(ii)] {\rm[\lean{odd_split_stepping_up_sharp}]} Let $k\ge 5$ be odd,
let $s_i\ge k+1$ for every $i$, and let $h\ge0$ be an integer with
$2^h<2(k+1)$. Then $2^N\arrownot(s'_i)^{k+1}$ with $s'_a=s_a+1$,
$s'_b=2s_b+k-2h$ and $s'_i=s_i+1$ for every other $i$.
\item[(iii)] {\rm[\lean{six_uniform_sharp_thin_split}]} If $k=6$,
$C=\{a,b\}$, $s_a=7$ and $s_b=t\ge 7$, then $2^N\arrownot(8,\,2t-1)^7$.
\item[(iv)] {\rm[\lean{seven_uniform_nine_step},
\lean{seven_uniform_eleven_step}]} Let $k=7$ and $C=\{a,b\}$. If $s_a=8$
and $s_b=t\ge 13$, then $2^N\arrownot(9,\,t+2)^8$. If $s_a=10$ and
$s_b=t\ge 10$, then $2^N\arrownot(11,\,t+2)^8$.
\end{enumerate}
\end{thmD}

In (ii) the best choice is $h=\lceil\log_2(k+1)\rceil$, the largest $h$
with $2^h<2(k+1)$; it gives $s'_b=2s_b-1$ at $k=5$ and $s'_b=2s_b+1$ at
$k=7$ and $k=9$, and for the colouring of the proof this value of $s'_b$
cannot be lowered (Remark~\ref{rem:Diisharp}). The formal statement
\lean{odd_split_stepping_up_sharp} has $h$ as a parameter, with the
hypothesis $2^h<2(k+1)$; with $h=0$ and monotonicity it implies
\lean{odd_split_stepping_up}, the same statement with $s'_b=2s_b+k+1$.
By monotonicity, (iii) and (iv) also apply to inputs with $s_a\le 7$,
$s_a\le 8$ or $s_a\le 10$, and to smaller $t$ after raising $t$ to the
least allowed value. In (iii) and (iv) the formal statements name the
colours $0$ and $1$ of $\mathrm{Fin}\,2$, with $0$ in the role of $a$.
Taking $s_a=k+1$ we obtain the prices in Table~\ref{tab:price}.

\begin{table}[t]
\centering\small
\begin{tabular}{@{}llll@{}}
\toprule
$k$ & price here & from & published prices, palette fixed\\
\midrule
$3$ & $2^{n-1}+1$ & Rem.~\ref{rem:k3} & $4^n$ \ \cite[Thm.~2.4]{MS15b}\\
$4$ & $2^{n-1}+1$ & Rem.~\ref{rem:fallback} & $6n$ \cite[L.~2.5]{MS15b}; \ $10n$ \cite[L.~2.1]{MS17}\\
$5$ & $2n-1$ & D(ii) & $6n$; \ $12n$ \cite[L.~2.1]{MS17}, \cite[Thm.~7]{MS16}\\
$6$ & $2n-1$ & D(iii) & $6n$; \ $14n$\\
$7$ & $\max(n+2,\,15)$ & D(iv) & $6n$; \ $16n$\\
$8$ & $\max(n+2,\,33)$ & D(i) & $6n$; \ $18n$\\
odd $k\ge 9$ & $2n+k-2\lceil\log_2(k+1)\rceil$ & D(ii) & $6n$; \ $2(k+1)n$\\
 & $\max(n+2,\,2^{k-3}+1)$ & D(i) & \\
even $k\ge 10$ & $\max(n+2,\,2^{k-3}+1)$ & D(i) & $6n$; \ $2(k+1)n$\\
\bottomrule
\end{tabular}
\caption{Prices with the palette fixed: from $N\arrownot(k+1,n)^k$, each
lemma gives $2^N\arrownot(k+2,p)^{k+1}$ with the price $p$ shown; here
$n\ge k+1$, and at odd $k\ge9$ both prices shown apply. The price $6n$ is \cite[L.~2.5]{MS15b} (on $2^N$ points, by
its proof), stated for $n$ sufficiently large; $2(k+1)n$ is \cite[L.~2.1]{MS17}, which needs $n\ge
k+2$, and for $k\ge5$ also \cite[Thm.~7]{MS16}; $4^n$ at $k=3$ is the form
of \cite[Thm.~2.4]{MS15b}, for $n$ sufficiently large. At $k=4$, $10n$ is
smaller than our price from $n=8$ on (at $n=7$, $65<70$), and so is $6n$
for $n$ sufficiently large. At even $k\ge10$, our price is smaller than
$2(k+1)n$ exactly when $2(k+1)n>2^{k-3}+1$, and smaller than $6n$ exactly
when $6n>2^{k-3}+1$. With one to three new colours of threshold $k+2$,
\cite[Thm.~1.2]{JKSY} gives the price $n+1$ for every $k\ge3$.}
\label{tab:price}
\end{table}

\begin{corollary}[prices]\label{cor:price}
Let $k\ge5$, $n\ge k+1$ and $N\arrownot(k+1,n)^k$. Then
$2^N\arrownot(k+2,p)^{k+1}$ with the price $p$ of Table~\ref{tab:price}.
With the palette fixed, this price is smaller than the price $6n$ of
\cite[Lemma~2.5]{MS15b} (on $2^N$ points, by its proof; stated for $n$
sufficiently large) and the price $2(k+1)n$ of \cite[Lemma~2.1]{MS17}
and \cite[Theorem~7]{MS16} for $k=5,6,7,8$ and for every odd $k$. At even
$k\ge 10$ it is smaller than $2(k+1)n$ exactly when $2(k+1)n>2^{k-3}+1$,
which holds for every $n$ at $k=10$ and from $n=20$ at $k=12$, and smaller
than $6n$ exactly when $6n>2^{k-3}+1$, for example from $n=22$ at $k=10$
and from $n=86$ at $k=12$.
\end{corollary}

\begin{proof}
At $k=5$ use D(ii) with $h=3$, which gives $2n+5-6=2n-1$; at $k=6$ use
D(iii); at $k=7$ use the first part of D(iv), after raising $n$ to $13$ if
$n<13$; for $k\ge 8$ use D(i), and for odd $k\ge 9$ also D(ii) with
$h=\lceil\log_2(k+1)\rceil$. The comparisons are arithmetic: $2n-1<6n$;
$\max(n+2,15)<6n$ for $n\ge 3$; $\max(n+2,33)<6n$ for $n\ge 6$;
$2n+k-2h<6n$ for $n\ge k+1$; at even $k\ge10$ the price is
$\max(n+2,\,2^{k-3}+1)$, and $n+2<6n$; and $6n<2(k+1)n$ for $k\ge 3$.
\end{proof}

\begin{remark}[$k=3$; after \cite{JKSY} and \cite{MS15b}]\label{rem:k3}
At $k=3$, every $4$-set that is not a caterpillar is balanced, and the
colouring of \cite[Theorem~1.2]{JKSY} gives all of them a single new
colour. Merging that colour into the second colour gives the caterpillar
colouring that is $\chi(\lev(A))$ on caterpillars and colour $1$ on every
balanced $4$-set. For all positive integers $s$ and $t$, it shows: if
$N\arrownot(s,t)^3$, then $2^N\arrownot(s+1,\,2^{t-1}+1)^4$
[\lean{stepping_up_caterpillar}]. Mubayi and
Suk \cite[Theorem~2.4]{MS15b} use the colouring that gives the input colour
only to sets with monotone $\delta$'s and colours every other $4$-set blue;
from $N\arrownot(4,t)^3$ it gives $2^N\arrownot(5,4^t)^4$ for $t$
sufficiently large. The statement here has $2^{t-1}+1$ in place of $4^t$
and needs no largeness assumption. Without the merge, \cite{JKSY} gives
$(4,t)^3\to(5,t+1,5)^4$ for $t\ge4$, with one new colour.
\end{remark}

\begin{remark}[one fallback colour]\label{rem:fallback}
More generally, merging all non-caterpillar $(k+1)$-sets into one colour
$a$ gives the following, for every $k\ge 3$: if $N\arrownot(s_i)_{i\in
C}^k$ and $s_i\ge k$ for every $i\ne a$, then $2^N\arrownot(s'_i)^{k+1}$
with $s'_a=2^{s_a-1}+1$ and $s'_i=s_i+1$ for $i\ne a$
[\lean{caterpillar_palette_all_uniformities}; the variant
\lean{stepping_up_one_fallback_all_palettes} assumes $s_i\ge k$ for every
$i$]. With two colours, $s_a=n$ and the other size $k+1$, this is the price
$2^{n-1}+1$ of Table~\ref{tab:price} at $k=4$; at $k=3$ it contains
Remark~\ref{rem:k3} whenever $s\ge 3$. At $k=4$ this price is smaller than
the price $10n$ of \cite[Lemma~2.1]{MS17} for $n\le7$ (at $n=7$, $65<70$);
from $n=8$ on, $10n$ is smaller, and so is the price $6n$ of
\cite[Lemma~2.5]{MS15b} for $n$ sufficiently large.
\end{remark}

\section{Lemmas on the cube}\label{sec:lemmas}

Throughout, sets are finite subsets of $\cube$. We use without comment
that two points on the same side of a set $K$ satisfy
$\delta(u,v)<\delta(K)$, two points on different sides satisfy
$\delta(u,v)=\delta(K)$, and a subset of $K$ that meets both sides of $K$
has top split $\delta(K)$, with its intersections with the sides of $K$ as
its sides. Lemmas~\ref{lem:levels}--\ref{lem:other} are those of
\cite[pp.~5--7]{JKSY}, or immediate from them; we include short proofs to
keep the paper self-contained. Lemmas~\ref{lem:near}--\ref{lem:big} are new.

\begin{lemma}[levels; the equality is {\cite[Observation~2.3]{JKSY}}]\label{lem:levels}
For every nonempty $A$, $|\lev(A)|\le|A|-1$, with equality if $A$ is a
caterpillar.
\end{lemma}

\begin{proof}
Induction on $|A|$; the case $|A|=1$ is clear. For $|A|\ge2$,
$\lev(A)=\{\delta(A)\}\cup\lev(A^0)\cup\lev(A^1)$, and $\delta(A)$ lies in
neither $\lev(A^\varepsilon)$, so $|\lev(A)|\le 1+(|A^0|-1)+(|A^1|-1)$. If
$A$ is a caterpillar, one side is a single point $z$ and
$\lev(A)=\{\delta(A)\}\cup\lev(A\setminus\{z\})$ is a disjoint union, so
equality holds by induction. [Lean: \lean{cat_card}.]
\end{proof}

\begin{lemma}[{\cite[Observation~2.2]{JKSY}}]\label{lem:cat}
\leavevmode
\begin{enumerate}
\item[(a)] A set is a caterpillar if and only if none of its $4$-subsets is
balanced. In particular, subsets of caterpillars are caterpillars.
\item[(b)] If $P$ is a caterpillar and $\{z\}$ and $P$ are opposite at some
$x$, then $P\cup\{z\}$ is a caterpillar.
\item[(c)] If $m\ge4$, $|A|\ge m$ and every $m$-subset of $A$ is a
caterpillar, then $A$ is a caterpillar.
\end{enumerate}
\end{lemma}

\begin{proof}
(a) If $A$ is not a caterpillar, either both sides of $A$ have at least two
points, and two points from each side form a balanced $4$-set, or one side
is a single point $z$ and $A\setminus\{z\}$ is not a caterpillar, and we
use induction. Conversely, let $A$ be a caterpillar with sides $\{z\}$ and
$A'$, $A'$ a caterpillar. A $4$-subset of $A$ either lies in $A'$, and is
not balanced by induction, or contains $z$, and then its sides are $\{z\}$
and the other three points, so it is not balanced. (b) The sides of
$P\cup\{z\}$ are $P$ and $\{z\}$. (c) A balanced $4$-subset of $A$ would lie
in some $m$-subset. [Lean: \lean{cat_insert}, \lean{attach_side},
\lean{cat_local}.]
\end{proof}

\begin{lemma}[realisation; {\cite[Observation~2.4]{JKSY}}]\label{lem:realise}
Let $D$ be a nonempty caterpillar and $S\subseteq\lev(D)$. Then there is
$B\subseteq D$ with $|B|=|S|+1$ and $\lev(B)=S$.
\end{lemma}

\begin{proof}
Induction on $|D|$; for $|D|=1$, $S=\emptyset$ and $B=D$. Otherwise $D$ has
sides $\{z\}$ and $D'$, with $D'$ a caterpillar, and
$\lev(D)=\{x\}\cup\lev(D')$ with $x=\delta(D)\notin\lev(D')$. If $x\notin
S$, apply induction in $D'$. If $x\in S$, induction gives $B'\subseteq D'$
with $|B'|=|S|$ and $\lev(B')=S\setminus\{x\}$; then $B=B'\cup\{z\}$ has
sides $B'$ and $\{z\}$, so $\lev(B)=\{x\}\cup\lev(B')=S$. [Lean:
\lean{realise}.]
\end{proof}

\begin{lemma}[caterpillar bound; the caterpillar case of {\cite[proof of Theorem~1.2]{JKSY}}]\label{lem:catbound}
Let $\psi$ be a caterpillar colouring over $\chi$, let $i\in C$ and
$s\ge0$, and suppose every $s$-subset of $X$ contains a $k$-subset whose
$\chi$-colour is not $i$. If $K$ is $i$-monochromatic, then every
caterpillar contained in $K$ has at most $s$ points; that is,
$\rank(K)\le s$.
\end{lemma}

\begin{proof}
Let $D\subseteq K$ be a caterpillar with $s+1$ points. By
Lemma~\ref{lem:levels}, $|\lev(D)|=s$, so $\lev(D)$ contains a $k$-set $S$
with $\chi(S)\ne i$. By Lemma~\ref{lem:realise}, $S=\lev(B)$ for some
$B\subseteq D$ with $k+1$ points; $B$ is a caterpillar, so
$\psi(B)=\chi(S)\ne i$, although $B\subseteq K$. [Lean: \lean{cat_bound}.]
\end{proof}

\begin{lemma}[colours used only on caterpillars; after {\cite{JKSY}}]\label{lem:other}
Let $k\ge3$, let $\psi$, $\chi$, $i$ and $s$ be as in
Lemma~\ref{lem:catbound} with $s\ge k$, and suppose $\psi$ gives the colour
$i$ to no $(k+1)$-set that is not a caterpillar. Then no $(s+1)$-subset of
$\cube$ is $i$-monochromatic.
\end{lemma}

\begin{proof}
If $K$ is $i$-monochromatic with $|K|=s+1\ge k+1$, all of its
$(k+1)$-subsets are caterpillars, so $K$ is a caterpillar by
Lemma~\ref{lem:cat}(c) with $m=k+1\ge4$, and $|K|\le s$ by
Lemma~\ref{lem:catbound}. [Lean: \lean{mono_other} and its variants.]
\end{proof}

\begin{lemma}[near-caterpillars]\label{lem:near}
\leavevmode
\begin{enumerate}
\item[(a)] Subsets of near-caterpillars are near-caterpillars.
\item[(b)] If $P$ is a near-caterpillar and $\{z\}$ and $P$ are opposite at
some $x$, then $P\cup\{z\}$ is a near-caterpillar.
\item[(c)] Let $|A|\ge2$, with sides $P$ and $Q$. Then $A$ is a
near-caterpillar if and only if $|P|=1$ and $Q$ is a near-caterpillar, or
$|Q|=1$ and $P$ is a near-caterpillar, or $|P|=2$ and $Q$ is a caterpillar,
or $|Q|=2$ and $P$ is a caterpillar.
\item[(d)] A set that is not a near-caterpillar has a subset with at most
six points that is not a near-caterpillar. Hence, if $m\ge6$, $|A|\ge m$
and every $m$-subset of $A$ is a near-caterpillar, then $A$ is a
near-caterpillar.
\end{enumerate}
\end{lemma}

\begin{proof}
(a) If $A\setminus\{z\}$ is a caterpillar and $B\subseteq A$, then
$B\setminus\{z\}$ is a caterpillar. (b) Let $P\setminus\{w\}$ be a
caterpillar. Then
$(P\cup\{z\})\setminus\{w\}\subseteq(P\setminus\{w\})\cup\{z\}$; the right
side is $\{z\}$ if $P\setminus\{w\}$ is empty, and a caterpillar by
Lemma~\ref{lem:cat}(b) otherwise, and subsets of caterpillars are
caterpillars. (c) If $|P|=1$ and $Q\setminus\{w\}$ is a caterpillar, then
$A\setminus\{w\}\subseteq P\cup(Q\setminus\{w\})$; the right side is $P$ if
$Q\setminus\{w\}$ is empty, and a caterpillar by Lemma~\ref{lem:cat}(b)
otherwise, so $A\setminus\{w\}$ is a caterpillar. If $|P|=2$ and $Q$ is a
caterpillar, removing a point of $P$ leaves a caterpillar. Conversely, let $A\setminus\{w\}$ be a caterpillar, say with
$w\in P$ (or $w\notin A$, when $A$ is a caterpillar and the claim is
clear). If $P=\{w\}$, then $Q$ is a caterpillar. Otherwise
$A\setminus\{w\}$ has sides $P\setminus\{w\}$ and $Q$, so either
$|P\setminus\{w\}|=1$ and $Q$ is a caterpillar, or $|Q|=1$ and
$P\setminus\{w\}$ is a caterpillar. (d) Let $A$ not be a near-caterpillar,
with sides $P$ and $Q$, $|P|\le|Q|$. If $|P|=1$, then $Q$ is not a
near-caterpillar, by (c), and we use induction. If $|P|=2$, then $Q$ is not
a caterpillar, so it contains a balanced $4$-set $F$, and $P\cup F$ is not
a near-caterpillar by (c). If $|P|\ge3$, three points of $P$ and three of
$Q$ form a set that is not a near-caterpillar by (c). The second statement
follows with (a). [Lean: \lean{near_sub}, \lean{nc_sub}, \lean{nc_insert},
\lean{near_local}, \lean{nc_local}, \lean{close_b}.]
\end{proof}

\begin{lemma}[rank]\label{lem:rank}
\leavevmode
\begin{enumerate}
\item[(a)] If $P$ and $Q$ are opposite at some $x$, then
$\rank(P\cup Q)=\max(\rank P,\rank Q)+1$.
\item[(b)] (Exchange.) Let $K$ have sides $L$ and $R$, let $A\subseteq L$
not be a caterpillar, let $p\in A$ lie outside some largest caterpillar
contained in $A$, and let $q\in R$. Then $A'=(A\setminus\{p\})\cup\{q\}$
has $|A'|=|A|$ and $\rank(A')=\rank(A)+1$, so $\gap(A')=\gap(A)-1$.
\item[(c)] For $p\in A$ and $q\notin A$, $\rank(A\setminus\{p\})\in\{\rank
A-1,\rank A\}$, and $\rank\bigl((A\setminus\{p\})\cup\{q\}\bigr)$ differs
from $\rank(A)$ by at most one. Consequently, if $B$ and $B'$ are
$m$-subsets of a set $K$ with $\rank(B)\le r\le\rank(B')$, then some
$m$-subset of $K$ has rank exactly $r$.
\item[(d)] If $|A|\ge5$ then $\rank(A)\ge4$; a balanced $4$-set has rank
$3$, and a $5$-set that is not a caterpillar has rank $4$. For nonempty
$A$, $|A|\le2^{\rank(A)-1}$; so $|A|>2^m$ implies $\rank(A)\ge m+2$.
\item[(e)] If $\rank(A\setminus\{p\})=\rank(A)$ for every $p\in A$, then
$2\rank(A)\le|A|+2$.
\item[(f)] A nonempty set $A$ is a near-caterpillar if and only if
$|A|\le\rank(A)+1$.
\end{enumerate}
\end{lemma}

\begin{proof}
(a) A caterpillar $D\subseteq P\cup Q$ that meets both $P$ and $Q$ has
sides $D\cap P$ and $D\cap Q$, one a single point and the other a
caterpillar; so $|D|\le\max(\rank P,\rank Q)+1$. A largest caterpillar of
$P$ with one point of $Q$ is a caterpillar by Lemma~\ref{lem:cat}(b), and
symmetrically. (b) A largest caterpillar of $A$ avoiding $p$ lies in
$A\setminus\{p\}$, so $\rank(A\setminus\{p\})=\rank(A)$, and (a) applied to
$A\setminus\{p\}\subseteq L$ and $\{q\}$ gives the claim. (c) Removing $p$
removes at most one point from a largest caterpillar, and adding $q$ adds at
most one. For the consequence, pass from $B$ to $B'$ by exchanging one point
of $B\setminus B'$ for one of $B'\setminus B$ at a time; the rank changes
by at most one at each exchange, so it takes the value $r$. (d) For a
$5$-set $B$: if a side is a single point $z$, then
$\rank(B)\ge\rank(B\setminus\{z\})+1\ge 3+1$ by (a), since every $4$-set
has rank at least $3$; otherwise its sides have $2$ and $3$ points and
$\rank(B)=3+1$. A balanced $4$-set has rank $2+1$. For the bound, use
induction and (a): $|P\cup Q|=|P|+|Q|\le2^{\rank P-1}+2^{\rank
Q-1}\le2^{\rank(P\cup Q)-1}$. (e) Induction on $|A|$; the hypothesis fails
for $|A|=1$, and $|A|=0$ is clear. Let $P,Q$ be the sides, $r_P=\rank P\ge
r_Q=\rank Q$. If $r_P=r_Q$, then $2\rank(A)=r_P+r_Q+2\le|P|+|Q|+2$. If
$r_P>r_Q$, removing the only point of $Q$ (if $|Q|=1$) would lower the rank
to $r_P$, so $|Q|\ge2$; and for $p\in P$ the hypothesis and (a) give
$\rank(P\setminus\{p\})=r_P$ (and $|P|\ge2$), so by induction $2r_P\le|P|+2$
and $2\rank(A)=2r_P+2\le|P|+4\le|A|+2$. (f) If $A\setminus\{z\}$ is a
caterpillar, $\rank(A)\ge|A|-1$; conversely a largest caterpillar misses at
most one point $z$ of $A$, and then $A\setminus\{z\}$ is a caterpillar.
[Lean: \lean{rank_split}, \lean{rank_union}, \lean{join_rank},
\lean{exchange}, \lean{swap_rank}, \lean{rank_erase_ge}, \lean{ivt},
\lean{rank_ge_four}, \lean{rank_bad_four}, \lean{rank_bad_five},
\lean{big_cat}, \lean{card_pow}, \lean{robust}, \lean{critical}.]
\end{proof}

\begin{lemma}[near-caterpillars from large caterpillars]\label{lem:big}
Let $k\ge3$. If $K$ is not a caterpillar and contains a caterpillar with at
least $k$ points, then $K$ has a $(k+1)$-subset that is a near-caterpillar
but not a caterpillar.
\end{lemma}

\begin{proof}
Let $T$ be a largest caterpillar in $K$, so $|T|\ge k$, and let $p\in
K\setminus T$. As $T\cup\{p\}$ is not a caterpillar, it contains a balanced
$4$-set $F$, and $p\in F$. Extend $F\setminus\{p\}$ to a $k$-subset $T'$ of
$T$. Then $T'\cup\{p\}$ has $k+1$ points, contains $F$, and becomes the
caterpillar $T'$ when $p$ is removed. [Lean: \lean{near_from_big},
\lean{nc_witness}.]
\end{proof}

\section{Proofs of Theorems A, B and C}\label{sec:proofs}

\paragraph{Common steps.} In each proof, $\psi$ is the caterpillar
colouring over $\chi$ whose rule for the sets that are not caterpillars is
stated at the start of the proof, and ``monochromatic'' refers to $\psi$.
The following facts are used throughout. Subsets of an $i$-monochromatic
set are $i$-monochromatic. By Lemma~\ref{lem:catbound}, every
$i$-monochromatic set $K$ has $\rank(K)\le s_i$; so an $i$-monochromatic
caterpillar has at most $s_i$ points, and an $i$-monochromatic
near-caterpillar has at most $s_i+1$ points (Lemma~\ref{lem:rank}(f)). For
every colour $i$ that the rule gives to no set outside the caterpillars,
Lemma~\ref{lem:other} shows that no $(s_i+1)$-set is $i$-monochromatic;
this settles every colour called ``every other $i$'' in the statements,
whose sizes are at least $k$. A balanced set is not a caterpillar, since
two points from each side form a balanced $4$-set (Lemma~\ref{lem:cat}(a)).
Every output size $s'_i$ is at least $k+1$, so for each colour $i$ that the
rule uses it remains to show that no $s'_i$-set is $i$-monochromatic. In
each case we find, inside a supposed $i$-monochromatic set, a
$(k+1)$-subset whose colour is not $i$, which is a contradiction.

\subsection{Proof of Theorem A}\label{sec:proofA}

Here $k=4$, and a $5$-set $A$ that is not a caterpillar receives $a$ if
$|A^0|$ is even and $b$ if $|A^0|$ is odd, where $A^0$ is the side of $A$
on which the points take the value $0$ at $\delta(A)$.

\paragraph{Two patterns.} Let $K$ have sides $K^0$ and $K^1$. If
$|K^0|\ge3$ and $|K^1|\ge2$, three points of $K^0$ and two of $K^1$ form a
balanced $5$-set $A$ with $|A^0|=3$, so $\psi(A)=b$. If $|K^0|\ge2$ and
$|K^1|\ge3$, two points of $K^0$ and three of $K^1$ form a balanced $5$-set
$A$ with $|A^0|=2$, so $\psi(A)=a$.

\paragraph{Claim.} Every $a$-monochromatic and every $b$-monochromatic set
is a near-caterpillar.

Let $K$ be $i$-monochromatic with $i\in\{a,b\}$; we use induction on
$|K|$. Sets with at most five points are near-caterpillars: removing a point
from a set of at most four points leaves a caterpillar, and a $5$-set that
is not a caterpillar has rank $4$ (Lemma~\ref{lem:rank}(d),(f)). Let
$|K|\ge6$. If a side of $K$ is a single point, the other side is
$i$-monochromatic, hence a near-caterpillar by induction, and so is $K$ by
Lemma~\ref{lem:near}(b). So let both sides have at least two points.

If $i=a$, the first pattern gives $|K^0|=2$, so $|K^1|\ge4$. If $K^1$ is a
caterpillar, $K$ is a near-caterpillar by Lemma~\ref{lem:near}(c).
Otherwise $K^1$ contains a balanced $4$-set $F$, and for $z\in K^0$ the
$5$-set $A=\{z\}\cup F$ is not a caterpillar and has $A^0=\{z\}$, so
$\psi(A)=b$, a contradiction.

If $i=b$, the second pattern gives $|K^1|=2$, so $|K^0|\ge4$. If $K^0$ is a
caterpillar, $K$ is a near-caterpillar. Otherwise a balanced $4$-set
$F\subseteq K^0$ and a point $z\in K^1$ give the $5$-set $A=F\cup\{z\}$,
which is not a caterpillar and has $|A^0|=4$, so $\psi(A)=a$, a
contradiction. This proves the claim.

By the claim and the common steps, an $a$-monochromatic set has at most
$s_a+1$ points and a $b$-monochromatic set at most $s_b+1$; the other
colours are settled by Lemma~\ref{lem:other} with $k=4$ and $s_i\ge4$. This
proves Theorem~A. [Lean: \lean{pattern_three_two},
\lean{pattern_two_three}, \lean{close_split}, \lean{close_cat}.]

\subsection{Proof of Theorem B(i)}\label{sec:proofBi}

Here $C=\{a,b\}$, and a $(k+1)$-set $A$ that is not a caterpillar receives
$a$ if $\gap(A)$ is even and $b$ if $\gap(A)$ is odd.

\paragraph{Exchange step.} Let $K$ have sides $L$ and $R$, and let
$A\subseteq L$ be a $(k+1)$-set with $\gap(A)\ge2$. With $p$ and $q$ chosen
as in Lemma~\ref{lem:rank}(b), the $(k+1)$-set
$A'=(A\setminus\{p\})\cup\{q\}\subseteq K$ has $\gap(A')=\gap(A)-1\ge1$. So
$A$ and $A'$ are non-caterpillar $(k+1)$-subsets of $K$ with different
colours, and $K$ is not monochromatic.

\paragraph{Colour $a$.} Let $K$ be $a$-monochromatic with $|K|\ge2k+1$; we
show that $K$ is a caterpillar. Let $L$ and $R$ be its sides, with
$|L|\ge|R|$, so $|L|\ge k+1$. A $(k+1)$-subset $A$ of $L$ that is not a
caterpillar has $\gap(A)\ge2$, since the odd gap $1$ would give colour $b$;
then the exchange step gives a contradiction. Hence every $(k+1)$-subset of
$L$ is a caterpillar, and so is $L$ by Lemma~\ref{lem:cat}(c). If
$|R|\ge2$, then $k-1$ points of $L$ and two points of $R$ form a balanced
$(k+1)$-set $B$, which is a near-caterpillar by Lemma~\ref{lem:near}(c); so
$\gap(B)=1$ and $\psi(B)=b$, a contradiction. Hence $R$ is a single point,
and $K$ is a caterpillar by Lemma~\ref{lem:cat}(b). So every
$a$-monochromatic set has at most $\max(s_a,2k)$ points. [Lean:
\lean{exchange}, \lean{red_side_cat}, \lean{large_red}.]

\paragraph{Colour $b$.} Let $K$ be $b$-monochromatic with $|K|\ge2k+1$; we
show that $K$ is a near-caterpillar, so that $|K|\le s_b+1$. Suppose not,
and let $L,R$ be its sides with $|L|\ge|R|$, so $|L|\ge k+1$. A
$(k+1)$-subset $A$ of $L$ with $\gap(A)\ge2$ has colour $a$ if its gap is
even and is excluded by the exchange step if its gap is odd; so every
$(k+1)$-subset of $L$ has gap at most $1$, and $L$ is a near-caterpillar by
Lemma~\ref{lem:rank}(f) and Lemma~\ref{lem:near}(d), as $k+1\ge6$. Since
$K$ is not a near-caterpillar, Lemma~\ref{lem:near}(c) gives $|R|\ge2$, and
$|R|\ge3$ if $L$ is a caterpillar.

If $L$ is a caterpillar, let $L'\subseteq L$ have $k-2$ points and
$R'\subseteq R$ three points; then $B=L'\cup R'$ has rank
$\max(k-2,3)+1=k-1$ by Lemma~\ref{lem:rank}(a), so $\gap(B)=2$ and
$\psi(B)=a$. If $L$ is not a caterpillar, let $L''\subseteq L$ be a set of
$k-1$ points containing a balanced $4$-set; $L''$ is a near-caterpillar
(Lemma~\ref{lem:near}(a)) but not a caterpillar, so $\rank(L'')=k-2$, and
with a set $R'$ of two points of $R$ the set $B=L''\cup R'$ again has rank
$k-1$ and colour $a$. Both cases contradict the choice of $K$. [Lean:
\lean{blue_side_near}, \lean{forbid_one}, \lean{forbid_two},
\lean{large_blue}.]

So no $a$-monochromatic set has $\max(s_a+1,2k+1)$ points, and no
$b$-monochromatic set has $\max(s_b+2,2k+1)$ points. The hypothesis
$s_a,s_b\ge k+1$ was not used.

\subsection{Proof of Theorem B(ii)}\label{sec:proofBii}

A $(k+1)$-set that is not a caterpillar receives $b$ if it is a
near-caterpillar and $a$ otherwise.

\paragraph{Colour $b$.} If $K$ is $b$-monochromatic and $|K|\ge k+1$,
every $(k+1)$-subset of $K$ is a caterpillar or a near-caterpillar, so $K$
is a near-caterpillar by Lemma~\ref{lem:near}(d), as $k+1\ge6$; hence
$|K|\le s_b+1$. [Lean: \lean{close_b}.]

\paragraph{Colour $a$.} Let $K$ be $a$-monochromatic and not a
caterpillar. No $(k+1)$-subset of $K$ is a near-caterpillar that is not a
caterpillar, so by Lemma~\ref{lem:big} every caterpillar in $K$ has at most
$k-1$ points, and $|K|\le2^{k-2}$ by Lemma~\ref{lem:rank}(d). An
$a$-monochromatic caterpillar has at most $s_a$ points. So no
$a$-monochromatic set has $\max(s_a+1,2^{k-2}+1)$ points. [Lean:
\lean{big_cat}, \lean{near_from_big}.]

\subsection{Proof of Theorem B(iii)}\label{sec:proofBiii}

Here $w\ge3$ and $2w+1\le k$, so $k\ge7$. Call a set \emph{$w$-sided} if
one side of its top split has between $3$ and $w$ points and the other side
is not a caterpillar (this is \lean{JSide} in the Lean file). A $(k+1)$-set
that is not a caterpillar receives $b$ if it is a near-caterpillar or
$w$-sided, and $a$ otherwise. By Lemma~\ref{lem:near}(c), a set $B$ is not
a near-caterpillar in each of the following cases: (N1) both sides of $B$
have at least three points; (N2) one side has two points and the other is
not a caterpillar; (N3) one side is a single point and the other is not a
near-caterpillar.

\paragraph{Colour $b$.} We show that a $b$-monochromatic set $K$ with
$|K|\ge k+w-1$ is a near-caterpillar, so that $|K|\le s_b+1$. Suppose not,
and let $P$ and $Q$ be the sides of $K$, with $|P|\le|Q|$. We find a
$(k+1)$-subset $B$ of $K$ that is not a caterpillar, not a near-caterpillar
and not $w$-sided; its colour is $a$, a contradiction. In each case $B$
meets both $P$ and $Q$, so its sides are $B\cap P$ and $B\cap Q$.
\begin{enumerate}
\item[(1)] $|P|\ge w+1$. Choose $m$ with $\max(w+1,\,k+1-|Q|)\le
m\le\min(|P|,\,k-w)$; this range is nonempty because $2w+1\le k$,
$|Q|\ge|P|\ge w+1$ and $|P|+|Q|\ge k+1$. Let $B$ consist of $m$ points of
$P$ and $k+1-m$ points of $Q$. Both sides of $B$ have at least $w+1\ge4$
points, so $B$ is balanced, not a near-caterpillar by (N1), and not
$w$-sided.
\item[(2)] $3\le|P|\le w$. Then $|Q|\ge k-1$. If $Q$ is a caterpillar, let
$B$ consist of three points of $P$ and $k-2$ points of $Q$: its sides have
$3$ and $k-2\ge5$ points, so it is balanced and not a near-caterpillar by
(N1); it is not $w$-sided, since its side of three points faces a
caterpillar and its other side has $k-2>w$ points. If $Q$ is not a
caterpillar, let $B$ consist of two points of $P$ and a $(k-1)$-subset of
$Q$ that is not a caterpillar: $B$ is balanced, not a near-caterpillar by
(N2), and not $w$-sided, since its sides have $2$ and $k-1>w$ points.
\item[(3)] $|P|=2$. As $K$ is not a near-caterpillar, $Q$ is not a
caterpillar (Lemma~\ref{lem:near}(c)), and $|Q|\ge k+w-3\ge k-1$; take $B$
as in the second case of (2).
\item[(4)] $|P|=1$. As $K$ is not a near-caterpillar, neither is $Q$
(Lemma~\ref{lem:near}(c)), so $Q$ contains a set $G$ of at most six points
that is not a near-caterpillar (Lemma~\ref{lem:near}(d)). As $|Q|\ge
k+w-2\ge k\ge6$, $G$ extends to a $k$-subset $Q'$ of $Q$. Then $B=P\cup Q'$
is not a near-caterpillar by (N3), hence not a caterpillar, and it is not
$w$-sided, as its sides have $1$ and $k>w$ points.
\end{enumerate}
So every $b$-monochromatic set has at most
$\max(s_b+1,\,k+w-2)$ points, and none has $\max(s_b+2,\,k+w-1)$ points.
[Lean: \lean{mono_b}; the formal proof, \lean{b_main} with
\lean{big_side}, \lean{b_thin} and \lean{side_cat}, takes the cases in
another order.]

\paragraph{Colour $a$.} Let $K$ be $a$-monochromatic and not a
caterpillar. A $(k+1)$-subset that is a near-caterpillar but not a
caterpillar has colour $b$, so $\rank(K)\le k-1$ by Lemma~\ref{lem:big}.
Hence no $(k+1)$-subset of $K$ is a caterpillar or a near-caterpillar, and
every $(k+1)$-subset of $K$ must not be $w$-sided. Put $c=2k-2w-8$; since
$k\ge 2w+1$ and $w\ge3$, $c\ge 2w-6\ge0$.

\emph{Claim: every $K'\subseteq K$ satisfies $|K'|\le2\rank(K')+c$.} We use
induction on $|K'|$. The claim holds if $K'$ is a caterpillar, as then
$|K'|=\rank(K')$. Otherwise let $P$ and $Q$ be the sides of $K'$. If one
side, say $Q$, has at most two points, then $\rank(K')\ge\rank(P)+1$ by
Lemma~\ref{lem:rank}(a), and by induction $|K'|\le|P|+2\le
2\rank(P)+c+2\le2\rank(K')+c$. So let both sides have at least three
points; then $r=\rank(K')\ge4$ by Lemma~\ref{lem:rank}(a), and
$2r+c\ge2k-2w\ge k+1$. If $|K'|\le k$ the claim follows, so let
$|K'|\ge k+1$. If $P$ is not a caterpillar, then $|P|\le k-w$: otherwise
put $q=\max(3,\,k+1-|P|)$, so that $3\le q\le w$, $q\le|Q|$ and $5\le
k+1-q\le|P|$; a $(k+1-q)$-subset of $P$ that is not a caterpillar,
together with $q$ points of $Q$, is a $w$-sided $(k+1)$-subset of $K$, a
contradiction. The same holds for $Q$. If neither side is a caterpillar,
$|K'|\le2(k-w)\le2r+c$. If $P$ is not a caterpillar and $Q$ is one, then
$|Q|=\rank(Q)\le r-1$ and $|K'|\le(k-w)+(r-1)\le2r+c$, since
$r+k-w-7\ge0$. If both sides are caterpillars, $|K'|\le2(r-1)$. This
proves the claim. [Lean: \lean{extract}, with \lean{noncat_bound} and
\lean{noncat_bound'}.]

With $K'=K$ the claim gives $|K|\le2(k-1)+c=4k-2w-10$. An
$a$-monochromatic caterpillar has at most $s_a$ points, so no
$a$-monochromatic set has $\max(s_a+1,\,4k-2w-9)$ points. [Lean:
\lean{mono_a}.]

\subsection{Proof of Theorem B(iv)}\label{sec:proofBiv}

A $(k+1)$-set that is not a caterpillar receives $b$ if it is a
near-caterpillar, $a$ if it is balanced but not a near-caterpillar, and $c$
if it is neither balanced nor a near-caterpillar.

\paragraph{Colour $b$.} As in the proof of Theorem~B(ii), a
$b$-monochromatic set with at least $k+1$ points is a near-caterpillar, so
it has at most $s_b+1$ points.

\paragraph{Colour $a$.} Let $K$ be $a$-monochromatic and not a
caterpillar, and suppose that a side $L$ of $K$ has at least $k$ points;
let $r$ be a point of the other side. If $L$ is a caterpillar,
Lemma~\ref{lem:big} gives a $(k+1)$-subset of $K$ of colour $b$. Otherwise
$L$ contains a $k$-set $L'$ that is not a caterpillar, and $B=L'\cup\{r\}$
has sides $L'$ and $\{r\}$; so $B$ is not balanced and not a caterpillar,
and its colour is $b$ or $c$. Both cases are contradictions, so both sides
of $K$ have at most $k-1$ points and $|K|\le2k-2$. Hence no
$a$-monochromatic set has $\max(s_a+1,2k-1)$ points. [Lean:
\lean{mono_a3}, \lean{nc_witness}.]

\paragraph{Colour $c$.} Let $K$ be $c$-monochromatic and not a
caterpillar, and suppose $|K|\ge2k-3$. Put $K_0=K$. As long as
$|K_i|\ge k+1$, the set $K_i$ is not a caterpillar and its top split has a
side that is a single point: otherwise two points from each side and $k-3$
further points of $K_i$ form a balanced $(k+1)$-set, of colour $a$ or $b$.
Let $z_{i+1}$ be that point and $K_{i+1}=K_i\setminus\{z_{i+1}\}$; then
$\{z_{i+1}\}$ and $K_{i+1}$ are opposite, and $K_{i+1}$ is not a
caterpillar by Lemma~\ref{lem:cat}(b). We obtain points
$z_1,\dots,z_j$ with $j=|K|-k\ge k-3$, and a $k$-set $K_j$ that is not a
caterpillar, so contains a balanced $4$-set $F$. Let
$B=F\cup\{z_1,\dots,z_{k-3}\}$, a $(k+1)$-set. The set $F$ is a
near-caterpillar, and adding $z_{k-3},\dots,z_1$ in this order keeps a
near-caterpillar by Lemma~\ref{lem:near}(b), since $z_i$ and $B\cap K_i$
are opposite. So $B$ is a near-caterpillar that contains $F$, and its colour
is $b$, a contradiction. Hence $|K|\le2k-4$, and no $c$-monochromatic set
has $\max(s_c+1,2k-3)$ points. [Lean: \lean{chain3}, \lean{mono_c3}.]

\subsection{Proof of Theorem C}\label{sec:proofC}

Here $k=6$, and a $7$-set $A$ that is not a caterpillar receives $a$ if
$\rank(A)=5$ and $b$ otherwise; by Lemma~\ref{lem:rank}(d) such a set has
rank $4$, $5$ or $6$.

\paragraph{Colour $a$.} We show that an $a$-monochromatic set $K$ that is
not a caterpillar has at most $8$ points. Suppose $|K|\ge9$. If
$\rank(K)\ge6$, Lemma~\ref{lem:big} gives a $7$-subset that is a
near-caterpillar but not a caterpillar; its rank is $6$, so its colour is
$b$. So $\rank(K)\le5$, and the sides $L$ and $R$ of $K$, with
$|L|\ge|R|$, have rank at most $4$ (Lemma~\ref{lem:rank}(a)). If both are
caterpillars, $|K|\le4+4$. If $|L|\ge7$, a $7$-subset of $L$ has rank at
most $4$ and colour $b$. So $|L|\le6$ and $|R|\ge3$. If $L$ is not a
caterpillar, a balanced $4$-subset of $L$ and three points of $R$ form a
$7$-set of rank $3+1=4$ (Lemma~\ref{lem:rank}(a),(d)), of colour $b$; if
$R$ is not a caterpillar, three points of $L$ and a balanced $4$-subset of
$R$ do the same. Each case is a contradiction. Hence an $a$-monochromatic
set with at least $9$ points is a caterpillar and has at most $s_a$ points;
as $s_a\ge8$, no $a$-monochromatic set has $s_a+1$ points.

\paragraph{Colour $b$.} We show that a $b$-monochromatic set $K$ with
$|K|\ge9$ is a near-caterpillar. A $7$-subset of $K$ of rank $5$ is not a
caterpillar and has colour $a$. So, by Lemma~\ref{lem:rank}(c), either every
$7$-subset of $K$ has rank at least $6$ or every one has rank at most $4$.
In the first case every $7$-subset is a near-caterpillar
(Lemma~\ref{lem:rank}(f)), and so is $K$ (Lemma~\ref{lem:near}(d)). In the
second case $\rank(K)\le4$, since a $7$-subset containing five points of a
largest caterpillar would have rank at least $5$; then $|K|\le8$ by
Lemma~\ref{lem:rank}(d), a contradiction. Hence a $b$-monochromatic set
with $s_b+2\ge10$ points would be a near-caterpillar with at most $s_b+1$
points; so none exists. The other colours are settled by
Lemma~\ref{lem:other}, as $s_i\ge8\ge6$. This proves Theorem~C.

\paragraph{Remark~\ref{rem:mixed}.} The proof used $s_a\ge8$ for colour
$a$, $s_b+2\ge9$ for colour $b$, and $s_i\ge6=k$ for the other colours, in
Lemma~\ref{lem:other}. So the hypotheses $s_a,s_b\ge8$ and $s_i\ge6$ for the
other colours suffice.

The formal proofs are organised by the sizes of the sides instead, through
the structural lemmas \lean{red_middle}, \lean{red_large},
\lean{red_structure}, \lean{blue_middle}, \lean{blue_large} and
\lean{blue_structure}.

\section{Proofs of Theorem D and of the remarks}\label{sec:proofsD}

We keep the conventions and the common steps of Section~\ref{sec:proofs}.

\subsection{Proof of Theorem D(i)}\label{sec:proofDi}

Here $k\ge7$ and $s_i\ge k+1$ for every $i$. A $(k+1)$-set $A$ that is not a
caterpillar receives $a$ if $\rank(A)=k-1$ and $b$ otherwise.

\paragraph{Colour $a$.} Let $K$ be $a$-monochromatic with $|K|=s_a+1\ge
k+2$. If $K$ is a caterpillar, then $\rank(K)=s_a+1$, against
Lemma~\ref{lem:catbound}. Otherwise $K$ contains a balanced $4$-set $W$;
let $K'\subseteq K$ be a $(k+2)$-set containing $W$, and let $q\in
K'\setminus W$. The $(k+1)$-set $K'\setminus\{q\}$ contains $W$, so it is
not a caterpillar, and as its colour is $a$, its rank is $k-1$; hence
$k-1\le\rank(K')\le k$ by Lemma~\ref{lem:rank}(c). Every $(k+1)$-subset
$K'\setminus\{p\}$ of $K'$ then has rank at most $k$, so it is not a
caterpillar, and as its colour is $a$, its rank is $k-1$. If $\rank(K')$
were $k$, removing a point outside a largest caterpillar of $K'$ would leave
a $(k+1)$-subset of rank $k$. So $\rank(K'\setminus\{p\})=\rank(K')=k-1$ for
every $p\in K'$, and Lemma~\ref{lem:rank}(e) gives $2(k-1)\le(k+2)+2$, that
is, $k\le6$, a contradiction. [Lean: \lean{mono_a}, \lean{robust}.]

\paragraph{Colour $b$.} Let $K$ be $b$-monochromatic with
$|K|=\max(s_b+2,\,2^{k-3}+1)$. As $|K|>2^{k-3}$, $\rank(K)\ge k-1$ by
Lemma~\ref{lem:rank}(d). Let $T\subseteq K$ be a caterpillar with $k-1$
points, and $A\subseteq K$ a $(k+1)$-set containing $T$ (note that
$|K|\ge2^{k-3}+1\ge k+1$). Then $\rank(A)\ge k-1$, and $\rank(A)=k-1$ would
make $A$ a set of colour $a$ that is not a caterpillar; so $\rank(A)\ge k$.
Every $(k+1)$-subset $B$ of $K$ has rank at least $k$: otherwise
$\rank(B)\le k-1\le\rank(A)$, and Lemma~\ref{lem:rank}(c) gives a
$(k+1)$-subset of $K$ of rank exactly $k-1$, which is not a caterpillar and
has colour $a$. So every $(k+1)$-subset of $K$ is a near-caterpillar
(Lemma~\ref{lem:rank}(f)), hence so is $K$ (Lemma~\ref{lem:near}(d), as
$k+1\ge6$), and $|K|\le\rank(K)+1\le s_b+1$, a contradiction. [Lean:
\lean{mono_b}, \lean{rank_lower}, \lean{card_pow}, \lean{ivt},
\lean{near_local}.]

The other colours are settled by Lemma~\ref{lem:other}. This proves
Theorem~D(i).

\subsection{Proof of Theorem D(ii)}\label{sec:proofDii}

Here $k\ge5$ is odd, so $k+1$ is even, and $s_i\ge k+1$ for every $i$. Call
a set \emph{odd-split} if both sides of its top split have an odd number of
points, at least three each (\lean{OddSplit} in the Lean file). A
$(k+1)$-set that is not a caterpillar receives $a$ if it is odd-split and
$b$ otherwise.

\paragraph{Colour $a$.} We first show that no $a$-monochromatic
$(k+2)$-set $K$ fails to be a caterpillar. Suppose $K$ is such a set, with
sides $P$ and $Q$.
\begin{enumerate}
\item[(1)] Let $P=\{z\}$ (the case $Q=\{z\}$ is symmetric). Then $Q$ is a
$(k+1)$-set of colour $a$. It is not a caterpillar, as otherwise $K$ would
be one (Lemma~\ref{lem:cat}(b)); so $Q$ is odd-split, with sides $S$ and
$T$. For $x\in S$, the $(k+1)$-set $B=\{z\}\cup(Q\setminus\{x\})$ has sides
$\{z\}$ and $Q\setminus\{x\}$, so it is not odd-split; and $Q\setminus\{x\}$
is balanced, since its sides $S\setminus\{x\}$ and $T$ have at least two and
at least three points, so $B$ is not a caterpillar. Hence $\psi(B)=b$.
[Lean: \lean{one_side}.]
\item[(2)] Let both sides have at least two points. As $|P|+|Q|=k+2$ is
odd, one side, say $P$, has an odd number of points, at least three, and
$|Q|$ is even. Removing a point of $P$ leaves a $(k+1)$-set whose sides
have the even sizes $|P|-1\ge2$ and $|Q|\ge2$; it is balanced and not
odd-split, so its colour is $b$. [Lean: \lean{even_case}.]
\end{enumerate}
Both cases contradict the choice of $K$. Now let $K$ be $a$-monochromatic
with $|K|=s_a+1\ge k+2$. If $K$ were not a caterpillar, a balanced
$4$-subset of $K$ would extend to a $(k+2)$-subset of $K$ that is not a
caterpillar, which we have just excluded [Lean: \lean{a_core}]. So $K$ is a
caterpillar with $s_a+1$ points, against Lemma~\ref{lem:catbound}.

\paragraph{Colour $b$.} Let $K$ be $b$-monochromatic, and let $h\ge0$ with
$2^h<2(k+1)$. We show that every $V\subseteq K$ with $|V|\ge2$ satisfies
\begin{equation}\label{eq:Dii}
|V|+2h+2\le2\rank(V)+k+1,
\end{equation}
by induction on $|V|$.

Let $|V|\le k+1$, and put $j=\rank(V)-1$; then $|V|\le2^j$ by
Lemma~\ref{lem:rank}(d), so $j\ge1$, and \eqref{eq:Dii} says
$|V|+2h\le2j+k+1$. If $h\le j$, this follows from $|V|\le k+1$. Otherwise
$h=j+1+d$ with $d\ge0$, and $2^{j+d}<k+1$ as $2^h<2(k+1)$; since $2^{j+d}$
and $k+1$ are even, $2^{j+d}+2\le k+1$. As $2^j+2d\le2^{j+d}$ (for $d\ge1$,
$2^{j+d}-2^j\ge2(2^d-1)\ge2d$), we get
$|V|+2h\le2^j+2d+2j+2\le2^{j+d}+2+2j\le2j+k+1$ [Lean: \lean{cat_log},
\lean{sharp_arith}].

Let $|V|\ge k+2$, with sides $P$ and $Q$. Suppose both sides have at least
three points, and choose an odd $m$ with
$\max(3,\,k+1-|Q|)\le m\le\min(|P|,\,k-2)$. Such an $m$ exists: the range
is nonempty, as $|P|+|Q|\ge k+2$; it contains $3$ if $|Q|\ge k-2$; it is
$\{k-2\}$, and $k-2$ is odd, if $|Q|=3$; and otherwise it contains two
consecutive integers. Then $m$ points of $P$ and $k+1-m$ points of $Q$ form
a $(k+1)$-set whose sides have the odd sizes $m\ge3$ and $k+1-m\ge3$; it is
odd-split, so its colour is $a$, a contradiction [Lean: \lean{choose_m'},
\lean{b_split'}]. Hence one side, say $Q$, has at most two points, and
$|P|\ge k\ge2$. Then $\rank(V)\ge\rank(P)+1$ by Lemma~\ref{lem:rank}(a),
and by induction
$|V|+2h+2\le|P|+2h+4\le2\rank(P)+k+3\le2\rank(V)+k+1$ [Lean:
\lean{b_extract_sharp}].

With $V=K$ and Lemma~\ref{lem:catbound}, a $b$-monochromatic set with at
least two points has at most $2s_b+k-2h-1$ points; as $2s_b+k-2h\ge2$, no
$b$-monochromatic set has $2s_b+k-2h$ points.

The other colours are settled by Lemma~\ref{lem:other}. This proves
Theorem~D(ii).

\begin{remark}[Theorem~D(ii) is sharp for its colouring]\label{rem:Diisharp}
Let $k\ge5$ be odd, $H=\lceil\log_2(k+1)\rceil$ and $n\ge k+1$. Let
$|X|=n-1$, identify $X$ with $\{0,\dots,n-2\}$ and the points of $\cube$
with the integers $0,\dots,2^{n-1}-1$ written in binary, and let $\chi$ give
the colour $b$ to every $k$-subset of $X$; then $\chi$ avoids
$(s_a,s_b)=(k+1,n)$. For the colouring $\psi$ of the proof above, the set
\[
K=\{0,1,\dots,k\}\cup\{2^\ell,\,2^\ell+1:\ H\le\ell\le n-2\}
\]
of $k+1+2(n-1-H)=2n+k-2H-1$ points is $b$-monochromatic, so the size
$2s_b+k-2H$ of Theorem~D(ii) cannot be lowered for this colouring. Indeed,
let $W\subseteq K$ have $k+1$ points. If $W=\{0,\dots,k\}$, its top split
is $H-1$, and its sides have the even sizes $2^{H-1}$ and $k+1-2^{H-1}$.
Otherwise let $\ell$ be the largest index with
$W\cap\{2^\ell,2^\ell+1\}\ne\emptyset$; then the top split of $W$ is $\ell$,
and this intersection, with at most two points, is a side of $W$. In
neither case is $W$ odd-split, so $\psi(W)=b$, by the rule or, if $W$ is a
caterpillar, because $\chi$ is constant. We have also checked by computer,
for $k=5,7,9$ and $n=k+1,\dots,k+4$, that no $(k+1)$-subset of $K$ is
odd-split. The existence of such a $b$-monochromatic set of
$2n+k-2H-1$ points, for this $\chi$ and every odd $k\ge5$ and $n\ge k+1$,
is formalized [\lean{odd_split_sharpness_example}].
\end{remark}

\subsection{Proof of Theorem D(iii)}\label{sec:proofDiii}

Here $k=6$, $C=\{a,b\}$, $s_a=7$ and $s_b=t\ge7$. Call a set \emph{thin} if
one side of its top split has exactly two points and the other side is not
a caterpillar (\lean{Thin} in the Lean file). A $7$-set that is not a
caterpillar receives $a$ if it is thin and $b$ otherwise.

\paragraph{Colour $a$.} Let $K$ be an $a$-monochromatic $8$-set, with sides
$L$ and $R$, $|L|\ge|R|$.
\begin{enumerate}
\item[(1)] If $|L|\ge4$ and $|R|\ge3$, four points of $L$ and three of $R$
form a balanced $7$-set with sides of $4$ and $3$ points; it is not thin, so
its colour is $b$. [Lean: \lean{red_middle}.]
\item[(2)] If $|R|=2$, then $|L|=6$. If $L$ is a caterpillar, five points of
$L$ together with $R$ form a balanced $7$-set whose side of five points is
a caterpillar; it is not thin, so its colour is $b$. If $L$ is not a
caterpillar, then $L\cup\{r\}$, for $r\in R$, is not a caterpillar and has
sides of $6$ points and $1$ point; it is not thin, so its colour is $b$.
\item[(3)] If $R=\{r\}$, then for every $6$-subset $L'$ of $L$ the $7$-set
$L'\cup\{r\}$ has sides of $6$ points and $1$ point, so it is not thin, and
as its colour is $a$, it is a caterpillar. So every $6$-subset of $L$ is a
caterpillar, hence so is $L$ (Lemma~\ref{lem:cat}(c)), and so is $K$
(Lemma~\ref{lem:cat}(b)). But an $a$-monochromatic caterpillar has at most
$s_a=7$ points. [Lean: \lean{red_large}, \lean{red_structure}.]
\end{enumerate}
Each case is a contradiction, so no $8$-set is $a$-monochromatic.

\paragraph{Colour $b$.} Let $K$ be $b$-monochromatic. First, if
$K'\subseteq K$ has sides $L$ and $R$ with $|L|\ge5$ and $|R|\ge2$, then $L$
is a caterpillar: otherwise $L$ contains a $5$-set $L'$ that is not a
caterpillar (a balanced $4$-set and one more point), and $L'$ together with
two points of $R$ is a thin $7$-set, of colour $a$. [Lean:
\lean{blue_side_cat}.] We show that every $K'\subseteq K$ satisfies
\[
|K'|+2\le2\rank(K')\qquad\text{or}\qquad |K'|\le\rank(K')+4,
\]
by induction on $|K'|$ [Lean: \lean{blue_extract}]. If $|K'|\le8$, the
second inequality holds, since $\rank(K')\ge4$ when $|K'|\ge5$
(Lemma~\ref{lem:rank}(d)) and $\rank(K')\ge1$ when $K'$ is nonempty. Let
$|K'|\ge9$, with sides $L$ and $R$, $|L|\ge|R|$; so $|L|\ge5$.
\begin{enumerate}
\item[(1)] If $|R|=1$, then $\rank(K')=\rank(L)+1$ by
Lemma~\ref{lem:rank}(a) and $|K'|=|L|+1$, so either inequality for $L$
gives the same inequality for $K'$.
\item[(2)] If $2\le|R|\le4$, then $L$ is a caterpillar, so
$\rank(K')=|L|+1$, as $\rank(R)\le4<|L|$, and $|K'|\le|L|+4\le\rank(K')+4$.
\item[(3)] If $|R|\ge5$, both sides are caterpillars, $\rank(K')=|L|+1$, and
$|K'|+2\le2|L|+2=2\rank(K')$.
\end{enumerate}
With $K'=K$ and $\rank(K)\le t$ (Lemma~\ref{lem:catbound}) we get
$|K|\le\max(2t-2,\,t+4)=2t-2$, as $t\ge6$. So no $b$-monochromatic set has
$2t-1$ points. This proves Theorem~D(iii).

\subsection{Proof of Theorem D(iv)}\label{sec:proofDiv}

Here $k=7$ and $C=\{a,b\}$, and both parts use the same colouring. An
$8$-set that is not a caterpillar has rank $4$, $5$, $6$ or $7$
(Lemma~\ref{lem:rank}(d)); it receives $a$ if its rank is $4$ or $6$, and
$b$ if its rank is $5$ or $7$.

\paragraph{Colour $a$.} We show that every $a$-monochromatic set with at
least $9$ points is a caterpillar. By Lemma~\ref{lem:cat}(c) with $m=9$, it
suffices to show this for an $a$-monochromatic $9$-set $K$. Suppose $K$ is
not a caterpillar, and let $r=\rank(K)$; then $5\le r\le8$, as
$9\le2^{r-1}$ (Lemma~\ref{lem:rank}(d)). If $r$ is $5$ or $7$, removing a
point outside a largest caterpillar of $K$ leaves an $8$-set of rank $r$,
which is not a caterpillar and has colour $b$. If $r$ is $6$ or $8$, then
$2r>|K|+2$, so by Lemma~\ref{lem:rank}(e) some $p\in K$ has
$\rank(K\setminus\{p\})\ne r$, hence $\rank(K\setminus\{p\})=r-1\in\{5,7\}$
by Lemma~\ref{lem:rank}(c); again $K\setminus\{p\}$ is not a caterpillar and
has colour $b$. Both are contradictions. [Lean: \lean{red_nine},
\lean{outside_best}, \lean{critical}, \lean{critical_join} in
\lean{seven_uniform_nine_step}.] So, for $s_a=8$ or $s_a=10$, an
$a$-monochromatic set with $s_a+1$ points would be a caterpillar with
$s_a+1$ points, against Lemma~\ref{lem:catbound}.

\paragraph{Colour $b$.} We show that every $b$-monochromatic set $K$ with
at least $12$ points is a near-caterpillar. Then $|K|\le s_b+1$, so no
$b$-monochromatic set has $\max(s_b+2,12)$ points, which is $t+2$ in both
parts. An $8$-subset of $K$ that is not a caterpillar and has rank $4$ or
$6$ would have colour $a$; so every $8$-subset of $K$ has rank $5$, $7$ or
$8$. If one of them had rank $5$ and another rank at least $7$,
Lemma~\ref{lem:rank}(c) would give an $8$-subset of rank $6$. So either
every $8$-subset of $K$ has rank at least $7$, or every one has rank $5$. In
the first case every $8$-subset is a near-caterpillar
(Lemma~\ref{lem:rank}(f)), and so is $K$ (Lemma~\ref{lem:near}(d)). In the
second case $\rank(K)=5$, since an $8$-subset containing six points of a
largest caterpillar of $K$ would have rank at least $6$. Then both sides of
$K$ have rank at most $4$ (Lemma~\ref{lem:rank}(a)). If neither side were a
caterpillar, a balanced $4$-subset of each would together form an $8$-set
of rank $3+1=4$ (Lemma~\ref{lem:rank}(a),(d)), of colour $a$. So one side
$R$ is a caterpillar, and $|R|=\rank(R)\le4$. The other side $L$ has at
most $7$ points, since an $8$-subset of $L$ would have rank at most $4$,
hence exactly $4$ (Lemma~\ref{lem:rank}(d)), and colour $a$. So $|K|\le11$,
a contradiction. This proves Theorem~D(iv).

The formal proofs are organised differently. The first file proves the
statement for colour $b$ only for sets of at least $15$ points
(\lean{blue_large}, \lean{blue_structure}), whence its hypothesis
$t\ge13$; the second proves it for sets of at least $12$ points
(\lean{blue_middle}, \lean{blue_large}, \lean{blue_structure}), and the
statement for colour $a$ for sets of at least $11$ points
(\lean{red_middle}, \lean{red_large}, \lean{red_structure}).

\begin{remark}\label{rem:Div}
The argument proves more than Theorem~D(iv): for $k=7$, two colours,
$s_a\ge8$ and every $s_b$, the colouring gives
$2^N\arrownot(s_a+1,\,\max(s_b+2,12))^8$. In particular
$(s_a,s_b)\mapsto(s_a+1,s_b+2)$ whenever $s_a\ge8$ and $s_b\ge10$. This
would give the price $\max(n+2,12)$ at $k=7$ in Table~\ref{tab:price} and
$\nu(7)=10$ in Corollary~\ref{cor:floors}. This combined statement is not
formalized, and we do not use it elsewhere; it combines the argument for
colour $a$ of \lean{seven_uniform_nine_step}, which applies from $9$ points,
with the argument for colour $b$ of \lean{seven_uniform_eleven_step}, which
applies from $12$ points, and both files use this colouring.
\end{remark}

\subsection{Proofs of Remarks \ref{rem:k3} and \ref{rem:fallback}}\label{sec:proofRem}

\paragraph{Remark~\ref{rem:k3}.} Here $k=3$ and $C=\{0,1\}$. The colouring
gives colour $1$ to every balanced $4$-set (\lean{ctPeak} in the Lean file)
and $\chi(\lev(A))$ to every other $4$-set $A$; the latter are exactly the
caterpillar $4$-sets (Lemma~\ref{lem:cat}(a)), so this is a caterpillar
colouring. A $0$-monochromatic set $K$ has no balanced $4$-subset, so it is
a caterpillar (Lemma~\ref{lem:cat}(a)), and $|K|=\rank(K)\le s$ by
Lemma~\ref{lem:catbound}. A nonempty $1$-monochromatic set $K$ has
$\rank(K)\le t$ by Lemma~\ref{lem:catbound}, so $|K|\le2^{t-1}$ by
Lemma~\ref{lem:rank}(d). Hence no $0$-monochromatic set has $s+1$ points
and no $1$-monochromatic set has $2^{t-1}+1$ points. [Lean: \lean{ct_cat},
\lean{ct_deep}, \lean{ct_peak_four}.]

\paragraph{Remark~\ref{rem:fallback}.} Here every $(k+1)$-set that is not a
caterpillar receives $a$. For $i\ne a$, Lemma~\ref{lem:other} shows that no
$(s_i+1)$-set is $i$-monochromatic. A nonempty $a$-monochromatic set $K$ has
$\rank(K)\le s_a$ by Lemma~\ref{lem:catbound}, so $|K|\le2^{s_a-1}$ by
Lemma~\ref{lem:rank}(d), and no $a$-monochromatic set has $2^{s_a-1}+1$
points. [Lean: \lean{ct_bound}, \lean{ct_other}, \lean{ct_main_a};
\lean{other_noMono}, \lean{fallback_noMono}.]

\section{Consequences}\label{sec:consequences}

Throughout this section $t_0(x)=x$ and $t_{j+1}(x)=2^{t_j(x)}$.
Proposition~\ref{prop:two} is formalized. The bounds below follow from the
stated results by substitution and monotonicity; this arithmetic is ours
and is not formalized.

We compare them with the bounds given by the ordered-path theorem.
Moshkovitz and Shapira~\cite{MoSh14} determined the Ramsey numbers of
monotone tight paths; in the form of \cite[Theorem~2.1]{MSW15}, let
$\mathcal{P}_1$ be the disjoint union of two chains with $s-k$ and $t-k$
elements, and let $\mathcal{P}_{j+1}$ be the poset of down-sets of
$\mathcal{P}_j$, ordered by inclusion. Then the $k$-subsets of a set of
$|\mathcal{P}_k|$ integers can be coloured red and blue so that no $s$
integers $x_1<\dots<x_s$ have all the sets $\{x_j,\dots,x_{j+k-1}\}$ red,
and no $t$ integers have all of them blue. A monochromatic clique contains
such a sequence, so $R(s,t;k)\ge|\mathcal{P}_k|+1$; at $k=2$ this is the
bound $(s-1)(t-1)+1$ of Erd\H{o}s and Szekeres.

\subsection{Uniformity four}\label{sec:unif4}

At $k=3$, the step of Erd\H{o}s and Hajnal colours a $4$-set of the cube by
its $\delta$'s, in the order of Remark~\ref{rem:delta}: by the input
colouring of its levels if they are monotone, and otherwise by whether the
middle one is a local maximum or a local minimum \cite[\S4.7]{GRS90}. As
He, Nie, Wigderson and Yu do \cite[Definition~2.6]{HNWY}, we use one input
colouring for the $4$-sets whose $\delta$'s increase and another for those
whose $\delta$'s decrease. Let $\chi$ and $\chi'$ be colourings of
$\binom{X}{3}$ with colours $0$ and $1$. For a $4$-set
$A=\{v_1<v_2<v_3<v_4\}$ of $\cube$ let $\delta_j=\delta(v_j,v_{j+1})$. Let
$\psi(A)=0$ if $\delta_2>\delta_1$ and $\delta_2>\delta_3$, or if
$\delta_1<\delta_2<\delta_3$ and $\chi(\{\delta_1,\delta_2,\delta_3\})=0$,
or if $\delta_1>\delta_2>\delta_3$ and
$\chi'(\{\delta_1,\delta_2,\delta_3\})=0$; otherwise let $\psi(A)=1$. As
$v_2(\delta(v_1,v_2))=1$ and $v_2(\delta(v_2,v_3))=0$, we have
$\delta_1\ne\delta_2$ and $\delta_2\ne\delta_3$, so
\[
\psi(A)=\begin{cases}
\chi(\{\delta_1,\delta_2,\delta_3\}) & \text{if } \delta_1<\delta_2<\delta_3,\\
\chi'(\{\delta_1,\delta_2,\delta_3\}) & \text{if } \delta_1>\delta_2>\delta_3,\\
0 & \text{if } \delta_2>\delta_1 \text{ and } \delta_2>\delta_3,\\
1 & \text{if } \delta_2<\delta_1 \text{ and } \delta_2<\delta_3.
\end{cases}
\]
With $\chi'=\chi$ this is the classical colouring. In the notation
of~\cite{HNWY}, the $4$-sets of colour $0$ form the stepping-up of
$(G_1,G_2,\{T_{2,2}\})$, where $G_1$ is the colour class $0$ of $\chi$ and
$G_2$ is that of $\chi'$ with the order of the levels reversed. If $\chi$
and $\chi'$ avoid $t$ and $t'$ in colour $1$, \cite[Lemmas~2.8 and~2.9]{HNWY}
show that every $1$-monochromatic set for $\psi$ has at most $t+t'+6$
points. Proposition~\ref{prop:two} lowers this to $t+t'-2$ and bounds
colour $0$ in the same way.

\begin{proposition}[the step of~\cite{HNWY} with two input colourings; \lean{stepping_up_two_colourings}]\label{prop:two}
Let $s,t,s',t'\ge2$. If $\chi$ avoids $(s,t)$ and $\chi'$ avoids
$(s',t')$, then $\psi$ avoids $(s+s'-1,\,t+t'-1)$. Hence, if
$N\arrownot(s,t)^3$ and $N\arrownot(s',t')^3$, then
$2^N\arrownot(s+s'-1,\,t+t'-1)^4$.
\end{proposition}

\begin{proof}
We use two standard facts \cite[\S4.7]{GRS90}: if $v_1<\dots<v_m$ and
$\delta_j=\delta(v_j,v_{j+1})$, then $\delta_j\ne\delta_{j+1}$, and
$\delta(v_j,v_{j'})=\max\{\delta_j,\dots,\delta_{j'-1}\}$ for $j<j'$. Let
$K$ be $0$-monochromatic for $\psi$, with $m\ge2$ points $v_1<\dots<v_m$.
For $j\le m-3$, the colour $0$ of $\{v_j,\dots,v_{j+3}\}$ shows that
$\delta_{j+1}$ is not smaller than both $\delta_j$ and $\delta_{j+2}$; so
the sequence $\delta_1,\dots,\delta_{m-1}$ increases up to its largest term
$\delta_i$ and then decreases. For $p<q<r\le i$, the set
$\{v_p,v_{p+1},v_{q+1},v_{r+1}\}$ has the increasing $\delta$'s
$\delta_p,\delta_q,\delta_r$, so its colour $0$ gives
$\chi(\{\delta_p,\delta_q,\delta_r\})=0$. Thus all $3$-subsets of the
$i$-set $\{\delta_1,\dots,\delta_i\}$ have $\chi$-colour $0$, and $i\le s-1$
as $\chi$ avoids $s$ in colour $0$. For $i\le p<q<r\le m-1$, the set
$\{v_p,v_q,v_r,v_{r+1}\}$ has the decreasing $\delta$'s
$\delta_p,\delta_q,\delta_r$, so $\chi'(\{\delta_p,\delta_q,\delta_r\})=0$,
and $m-i\le s'-1$. Hence $m\le s+s'-2$. For colour $1$ the argument is the
same with the directions exchanged: the $\delta$'s decrease down to their
smallest term $\delta_i$ and then increase, the first run gives $i\le t'-1$
through $\chi'$, and the second gives $m-i\le t-1$ through $\chi$; so
$m\le t+t'-2$.
\end{proof}

\begin{corollary}\label{cor:unif4}
$R(8,8;4)>2^{37}$, $R(6,9;4)>2^{37}$, $R(5,17;4)>2^{37}$ and
$R(7,9;4)>2^{70}$.
\end{corollary}

\begin{proof}
In~\cite{Lys26}, $R(4,5;3)\ge38$ and $R(4,6;3)\ge71$ are proved by explicit
colourings $\chi_1$ of the triples of $37$ points and $\chi_2$ of the
triples of $70$ points. On the points $0,\dots,36$, $\chi_1$ is the image
under $x\mapsto2x\bmod37$ of the colouring in the earlier
manuscript~\cite{Bersenev} that shows $R(4,5;3)\ge38$. Let $\bar\chi_1$ and $\bar\chi_2$ be these
colourings with the two colours exchanged, so that $37\arrownot(5,4)^3$ by
$\bar\chi_1$ and $70\arrownot(6,4)^3$ by $\bar\chi_2$.
Proposition~\ref{prop:two} with $\chi=\chi_1$, $(s,t)=(4,5)$,
$\chi'=\bar\chi_1$ and $(s',t')=(5,4)$ gives $2^{37}\arrownot(8,8)^4$.
Remark~\ref{rem:k3} gives $2^{37}\arrownot(6,\,2^3+1)^4$ from
$\bar\chi_1$, $2^{37}\arrownot(5,\,2^4+1)^4$ from $\chi_1$, and
$2^{70}\arrownot(7,\,2^3+1)^4$ from $\bar\chi_2$.
\end{proof}

At $k=4$, $\mathcal{P}_3$ is the poset of partitions that fit in an
$(s-3)\times(t-3)$ box, and the ordered-path theorem gives
$R(8,8;4)\ge2\,725\,285\,452$, $R(6,9;4)\ge21\,761$,
$R(5,17;4)\ge32\,769$ and $R(7,9;4)\ge161\,960\,221$. So the bound
$R(8,8;4)>2^{37}=137\,438\,953\,472$ exceeds the value $2\,725\,285\,452$
implied by the ordered-path theorem~\cite{MoSh14,MSW15} and the derived
value $1\,043\,701$ of~\cite{Hashimoto}. To our knowledge,
the four bounds of Corollary~\ref{cor:unif4} are the best known. The
classical step, with $\chi'=\chi$, gives $(7,9)$ from $\chi_1$ and $(9,7)$
from $\bar\chi_1$; the bound at $(8,8)$ uses both.

\subsection{Uniformity five}

By Theorem~A, $R(s+2,t+2;5)>2^{R(s,t;4)-1}$ for all $s,t\ge4$. From the
same input, \cite[Theorem~4(1)]{CFS13}, which adds $3$ to both sizes at
$k=4$, gives $R(s+3,t+3;5)>2^{R(s,t;4)-1}$, a bound that follows from ours
by monotonicity. Table~\ref{tab:unif5} applies Theorem~A to two published
colourings and to the colouring of Proposition~\ref{prop:858}. The bound
$R(5,5;4)\ge49$ is reported in a data deposit of 2026
by \"Ozdemir~\cite{Ozdemir} from a colouring of the projective line that is
invariant under $\mathrm{PSL}(2,q)$, and $R(5,6;4)\ge201$ is proved
in~\cite{Lys26} by an explicit colouring of order $200$. In a preprint of
2026, Hashimoto~\cite{Hashimoto} reports an explicit colouring for
$R(5,7;4)\ge711$, on $\mathbb{F}_{709}\cup\{\infty\}$ and invariant under
$\mathrm{PGL}(2,709)$; Proposition~\ref{prop:858} gives a colouring of the
same kind on $\mathbb{F}_{857}\cup\{\infty\}$, so $R(5,7;4)\ge859$.

\begin{table}[t]
\centering\small
\begin{tabular}{@{}lll@{}}
\toprule
input & source & by Theorem~A\\
\midrule
$R(5,5;4)\ge49$ & \cite{Ozdemir} & $R(7,7;5)>2^{48}$\\
$R(5,6;4)\ge201$ & \cite{Lys26} & $R(7,8;5)>2^{200}$\\
$R(5,7;4)\ge859$ & Prop.~\ref{prop:858} & $R(7,9;5)>2^{858}$\\
\bottomrule
\end{tabular}
\caption{Bounds at uniformity five from colourings at uniformity
four: Theorem~A adds $2$ to both sizes.}
\label{tab:unif5}
\end{table}

At uniformity five, the ordered-path theorem gives $R(7,7;5)\ge1701$, and
its bounds for $R(7,8;5)$ and $R(7,9;5)$ are about $2^{32.5}$ and at most
$2^{461}$. The three bounds of Theorem~A in Table~\ref{tab:unif5} exceed
these values, and to our knowledge they are the best known lower bounds for
these numbers.

\subsection{Iterated steps}

\begin{corollary}\label{cor:iterate}
Let $l\ge2$, $k\ge5$, $m\ge1$ and $n\ge2k+m-1$. Then
\[
R_l\bigl(n+m+\lceil m/l\rceil;\,k+m\bigr)>t_m\bigl(R_l(n;k)-1\bigr).
\]
\end{corollary}

\begin{proof}
Let $N=R_l(n;k)-1$, so that $N\arrownot(n)^k_l$. We apply $m$ steps, from
uniformity $j$ to $j+1$ for $j=k,\dots,k+m-1$: Theorem~B(i) if $l=2$ and
Theorem~B(iv) if $l\ge3$, each time taking as $b$ a colour that has been $b$
least often so far (for $l=2$ we relabel the two colours as needed). At each
step every colour gains at least one, so before the step from $j$ to $j+1$
every size is at least $n+j-k\ge2j$, as $n\ge2k+m-1\ge j+k$. So the floors of
Theorems~B(i) and~B(iv) are inactive: colour $b$ gains exactly two and every
other colour exactly one. After $m$ steps each colour has been $b$ at most
$\lceil m/l\rceil$ times, so every size is at most $n+m+\lceil m/l\rceil$,
and the ground set has $t_m(N)$ points.
\end{proof}

For comparison, let $e$ be the number of even $j$ with $k\le j\le k+m-1$.
With two colours, \cite[Theorems~3 and~4]{CFS13} give $n+2m+e$ in place of
$n+m+\lceil m/2\rceil$. With $l\ge3$ colours, each step of
\cite[Theorem~4]{CFS13} raises the sum of the $l$ sizes by at least $l+2$ at
odd $j$ and by at least $l+3$ at even $j$; so after $m$ such steps some size
is at least $n+m+\lceil(2m+e)/l\rceil$, against our
$n+m+\lceil m/l\rceil$.

\subsection{The diagonal at even \texorpdfstring{$k$}{k}}

\begin{corollary}\label{cor:diag}
Let $k\ge4$ be even, and let $n\ge4$ if $k=4$ and $n\ge\nu(k)$ if $k\ge6$,
with $\nu$ as in Corollary~\ref{cor:floors}. Then
$r_{k+1}(n+2)>2^{r_k(n)-1}$.
\end{corollary}

\begin{proof}
Theorem~A for $k=4$, and Corollary~\ref{cor:floors} with monotonicity for
$k\ge6$.
\end{proof}

For two colours and even $k$, \cite[Theorem~3]{CFS13} gives
$r_{k+1}(n+3)>2^{r_k(n)-1}$, with no condition on $n$. For odd $k$ it gives
$n+2$, as we do.

\section{Two colourings}\label{sec:colourings}

The two colourings of this section were found by computer search and are
checked by computer; they are not formalized. The first gives the input
$R(5,7;4)\ge859$ of Table~\ref{tab:unif5}.

\subsection{The \texorpdfstring{$4$}{4}-subsets of the projective line over \texorpdfstring{$\mathbb{F}_{857}$}{F\_857}}\label{sec:line858}

Let $q$ be a prime and let $L_q=\mathbb{F}_q\cup\{\infty\}$ be the
projective line over $\mathbb{F}_q$, a set of $q+1$ points, on which
$\mathrm{PGL}(2,q)$ acts by the maps
$x\mapsto(\alpha x+\beta)/(\gamma x+\delta)$ with
$\alpha\delta-\beta\gamma\ne0$. For distinct points $a,b,c,d$ of $L_q$ the
cross-ratio
\[
[a,b;c,d]=\frac{(a-c)(b-d)}{(a-d)(b-c)},
\]
in which the two factors that contain $\infty$, if any, are cancelled
against each other, lies in $\mathbb{F}_q\setminus\{0,1\}$ and is unchanged
by every map of $\mathrm{PGL}(2,q)$. Reordering the four points replaces a
value $\lambda$ by one of $\lambda$, $1/\lambda$, $1-\lambda$,
$1/(1-\lambda)$, $\lambda/(\lambda-1)$ and $(\lambda-1)/\lambda$; we call
this set the \emph{class} of $\lambda$. As $\mathrm{PGL}(2,q)$ is sharply
$3$-transitive on $L_q$, a $\mathrm{PGL}(2,q)$-invariant colouring of the
$4$-subsets of $L_q$ is the same thing as a function
$\tau\colon\mathbb{F}_q\setminus\{0,1\}\to\{0,1\}$ that is constant on
classes, the colour of $\{a,b,c,d\}$ being $\tau([a,b;c,d])$; so it is
given by a table of $q$ entries, of which those at $0$ and $1$ are not
used. The colourings of $4$-subsets in~\cite{Lys26,Ozdemir} are of this
kind or invariant under the subgroup $\mathrm{PSL}(2,q)$.

For $q=857$ there are $143$ classes: the class $\{-1,2,1/2\}$ of three
values and $142$ classes of six values; no class has two values, as
$q\equiv2\pmod3$. Let $\tau_{858}$ take the value $0$ on the $51$ classes
whose smallest element, as an integer in $\{2,\dots,856\}$, is one of
{\small $2$, $4$, $6$, $11$, $13$, $19$, $20$, $21$, $23$, $27$, $29$,
$32$, $35$, $38$, $43$, $45$, $46$, $55$, $58$, $64$, $65$, $74$, $76$,
$83$, $86$, $88$, $89$, $93$, $109$, $112$, $115$, $117$, $118$, $135$,
$142$, $160$, $168$, $174$, $175$, $181$, $189$, $194$, $199$, $221$,
$226$, $234$, $243$, $254$, $255$, $297$, $317$,}
and the value $1$ on the other $92$. So $\tau_{858}$ is $0$ at $303$ of
the $855$ values, and $7\,946\,451\,942$ of the
$\binom{858}{4}=22\,423\,156\,470$ $4$-subsets of $L_{857}$ have
colour~$0$.

\begin{proposition}\label{prop:858}
The colouring of the $4$-subsets of $L_{857}$ in which $\{a,b,c,d\}$ has
the colour $\tau_{858}([a,b;c,d])$ has no $5$ points all of whose
$4$-subsets have colour $0$ and no $7$ points all of whose $4$-subsets have
colour $1$. Hence $858\arrownot(5,7)^4$, and $R(5,7;4)\ge859$.
\end{proposition}

\begin{proof}[Computational verification]
By the three programs described below.
\end{proof}

\paragraph{Search.} We found $\tau_{858}$ by a local search of the probSAT
type~\cite{probsat} over the $\mathrm{PGL}(2,857)$-invariant colourings,
with one unknown for each class. As $\mathrm{PGL}(2,q)$ is $3$-transitive
on $L_q$, it suffices to exclude the $0$-monochromatic sets of $5$ points
and the $1$-monochromatic sets of $7$ points that contain $\infty$, $0$
and~$1$. The conditions on $5$ points are listed in full. Those on $7$
points are too many to list; the search keeps the set of violated ones
exactly, and updates it by a search for cliques through one $4$-subset of
the class whose colour changes. From a random start it found $\tau_{858}$
after about $2.4\cdot10^6$ steps. A local search can only find a colouring;
what it finds is checked as follows.

\paragraph{Verification.} Three programs, written separately from each other
and from the search, checked $\tau_{858}$. The first builds the table from
the list of classes and their colours, and confirms that these classes
partition $\mathbb{F}_{857}\setminus\{0,1\}$, so that the colouring is
invariant under $\mathrm{PGL}(2,857)$. It then counts the $0$-monochromatic
sets of $5$ points and the $1$-monochromatic sets of $7$ points that
contain $\infty$, $0$ and $1$, and finds none; by $3$-transitivity this is
a complete check. The second, \path{anc/colourings/verify_affine.c},
assumes nothing about the table. It confirms, on each of the
$22\,423\,156\,470$ $4$-subsets of $L_{857}$, that the maps $x\mapsto x+1$
and $x\mapsto3x$, which fix $\infty$, preserve the colour. As $3$ is a
primitive root modulo $857$, these maps generate all the maps
$x\mapsto ux+v$ with $u\ne0$, and such maps move any two points of
$\mathbb{F}_{857}$ to $0$ and $1$; every set of at least $5$ points
contains two points of $\mathbb{F}_{857}$. So the program then grows, point
by point, the monochromatic sets that contain $0$ and $1$. It finds that
$129\,684$ of the $4$-subsets $\{0,1,x,y\}$ have colour $0$ and that
$27\,999\,760$ sets of $6$ points that contain $0$ and $1$ are
$1$-monochromatic; none of these extends by a further point. The second
program needs about seven minutes on four threads. The third,
\path{anc/colourings/verify_projective.cpp}, run by
\path{anc/colourings/check_projective.py}, confirms that the table is
constant on the cross-ratio classes, computes the colour of each $4$-subset
from its cross-ratio in homogeneous coordinates, and examines every one of
the $365\,085$ sets of $5$ points and the $22\,110\,642\,855$ sets of
$7$ points that contain $\infty$, $0$ and $1$. It finds no
$0$-monochromatic set of $5$ points and no $1$-monochromatic set of
$7$ points, in about $27$ minutes on one core.

\paragraph{Files.} The ancillary file
\path{anc/colourings/R574_858_points_rule.json} holds the table as a string
of $857$ characters, in the format of the ancillary files of~\cite{Lys26},
with the $51$ classes listed above. The SHA-256 digest of the string is
\begin{center}\small
\texttt{d5c58d63c0b8320ab89fb4cc76345856b0aa4529c1db653275dc11f181bdd376}.
\end{center}

\subsection{The triples of \texorpdfstring{$\mathbb{Z}_{100}$}{Z\_100}}\label{sec:c100}

Let $G(100,9)=\{x\mapsto 9^ix+b:\ 0\le i<10,\ b\in\mathbb{Z}_{100}\}$, the
group of $1000$ affine permutations of $\mathbb{Z}_{100}$ generated by the
translations and the multiplication by $9$, which has order $10$ modulo
$100$. It has $193$ orbits on the triples of $\mathbb{Z}_{100}$: $152$ of
size $1000$, $8$ of size $500$, $24$ of size $200$ and $9$ of size $100$.
Let $C_{100}$ be the colouring of the triples of $\mathbb{Z}_{100}$ in which
colour $0$ is the union of the orbits of the following $96$ triples, each
the lexicographically first of its orbit, and every other triple has
colour~$1$:

{\small\raggedright
$\{0,1,2\}$, $\{0,1,3\}$, $\{0,1,4\}$, $\{0,1,5\}$, $\{0,1,7\}$,
$\{0,1,9\}$, $\{0,1,12\}$, $\{0,1,16\}$, $\{0,1,21\}$, $\{0,1,24\}$,
$\{0,1,27\}$, $\{0,1,30\}$, $\{0,1,36\}$, $\{0,1,38\}$, $\{0,1,39\}$,
$\{0,1,41\}$, $\{0,1,44\}$, $\{0,1,45\}$, $\{0,1,47\}$, $\{0,1,49\}$,
$\{0,1,53\}$, $\{0,1,54\}$, $\{0,1,56\}$, $\{0,1,57\}$, $\{0,1,58\}$,
$\{0,1,59\}$, $\{0,1,64\}$, $\{0,1,65\}$, $\{0,1,66\}$, $\{0,1,73\}$,
$\{0,1,74\}$, $\{0,1,75\}$, $\{0,1,76\}$, $\{0,1,77\}$, $\{0,1,83\}$,
$\{0,1,84\}$, $\{0,1,85\}$, $\{0,1,86\}$, $\{0,1,94\}$, $\{0,1,96\}$,
$\{0,2,5\}$, $\{0,2,7\}$, $\{0,2,8\}$, $\{0,2,10\}$, $\{0,2,12\}$,
$\{0,2,14\}$, $\{0,2,15\}$, $\{0,2,17\}$, $\{0,2,25\}$, $\{0,2,28\}$,
$\{0,2,30\}$, $\{0,2,32\}$, $\{0,2,34\}$, $\{0,2,40\}$, $\{0,2,48\}$,
$\{0,2,50\}$, $\{0,2,65\}$, $\{0,2,67\}$, $\{0,2,75\}$, $\{0,3,7\}$,
$\{0,3,10\}$, $\{0,3,16\}$, $\{0,3,23\}$, $\{0,3,28\}$, $\{0,3,30\}$,
$\{0,3,37\}$, $\{0,3,43\}$, $\{0,3,47\}$, $\{0,3,50\}$, $\{0,3,57\}$,
$\{0,3,70\}$, $\{0,3,90\}$, $\{0,4,20\}$, $\{0,4,32\}$, $\{0,4,36\}$,
$\{0,4,52\}$, $\{0,5,25\}$, $\{0,5,35\}$, $\{0,5,40\}$, $\{0,5,45\}$,
$\{0,5,50\}$, $\{0,5,65\}$, $\{0,5,90\}$, $\{0,6,12\}$, $\{0,6,14\}$,
$\{0,6,34\}$, $\{0,6,40\}$, $\{0,8,20\}$, $\{0,10,20\}$, $\{0,10,25\}$,
$\{0,10,30\}$, $\{0,15,35\}$, $\{0,15,75\}$, $\{0,20,50\}$, $\{0,20,60\}$,
$\{0,25,50\}$.
\par}

\noindent These orbits are $77$ of size $1000$, $4$ of size $500$, $10$ of
size $200$ and $5$ of size $100$, so $81\,500$ triples have colour $0$ and
$80\,200$ have colour $1$.

\begin{proposition}\label{prop:c100}
No $5$ points of $\mathbb{Z}_{100}$ have all their triples in one colour of
$C_{100}$. Hence $100\arrownot(5,5)^3$, and $R(5,5;3)\ge101$.
\end{proposition}

\begin{proof}[Computational verification]
By the programs described below.
\end{proof}

This improves the bound $R(5,5;3)\ge99$ of~\cite{Lys26}, which comes from a
colouring of order $98$. As its two colour classes have different sizes, no
permutation of the points exchanges the colours of $C_{100}$. Among the
affine maps $x\mapsto ax+b$ of $\mathbb{Z}_{100}$, those that preserve
$C_{100}$ are exactly the maps of $G(100,9)$: every translation preserves
it, and for each of the $30$ units $a$ outside the subgroup $\langle9\rangle$
of order $10$, the map $x\mapsto ax$ preserves the colours of only $12.2\%$,
$31.0\%$ or $71.3\%$ of the triples.

\paragraph{Search and verification.} We found $C_{100}$ by exact search
over the $G(100,9)$-invariant colourings, with one Boolean unknown for each
of the $193$ orbits; as the group contains all translations, it suffices to
exclude the monochromatic sets of $5$ points that contain $0$. The SAT
solver CaDiCaL~\cite{cadical}, called through the PySAT
toolkit~\cite{pysat}, answered in about one minute. Four separately written
programs, none of which shares code with the search, checked $C_{100}$; one
of them examines all $\binom{100}{5}=75\,287\,520$ sets of $5$ points, in
each colour. Another, \path{anc/colourings/verify.py}, uses only the Python
standard library, reads only a plain list of the triples with their
colours, and needs a few seconds. The script
\path{anc/colourings/rebuild_from_rule.py} rebuilds $C_{100}$ from its group
and the $96$ triples above and compares the result with the stored
colouring. The SHA-256 digest of the colouring string, one character for
each triple of $\{0,\dots,99\}$ in lexicographic order, is
\begin{center}\small
\texttt{eb3bcc29ec00a29dae1322d87cbf10901832d7ca282c856aa3e6993d6553a6bc}.
\end{center}

\section{Limits and open problems}\label{sec:limits}

\paragraph{What the lemmas do not change.} Every step passes from $N$ to
$2^N$, so the tower heights of the resulting bounds are those of the
classical stepping-up lemma, and nothing in this paper bears on
$r_k(k+1,k+1)$, that is, on \cite[Problems~1.1 and~4.1]{BDHLW}.

\paragraph{Statements and proofs.} Some formal statements are weaker than
what their proofs give. The hypothesis $s_a,s_b\ge k+1$ of Theorem~B(i) is
not used. The proof of Theorem~C needs only $s_a\ge8$, $s_b\ge7$ and
$s_i\ge6$ for the other colours, while Remark~\ref{rem:mixed} assumes
$s_a,s_b\ge8$. Remark~\ref{rem:Div} extends Theorem~D(iv). These extensions
are proved by hand only.

\paragraph{Open problems.}
\begin{enumerate}
\item Is there, for some $k\ge3$, a palette-fixed step
$(s_a,s_b)\mapsto(s_a+1,s_b+1)$ for two colours, above some size floor?
With one to three new colours, \cite[Theorem~1.2]{JKSY} gives $+1$ on every
colour.
\item Is there, at some even $k\ge6$, a palette-fixed step
$(s_a,s_b)\mapsto(s_a+2,s_b+2)$ for all sizes at least $k$, as Theorem~A
gives at $k=4$?
\item With the palette fixed, is there a price $n+O(1)$ at $k=3$ or $k=4$?
We have $2^{n-1}+1$; the published prices are $4^n$ at $k=3$, and $6n$ and
$10n$ at $k=4$.
\item How far can the floors $\nu(k)$ of Corollary~\ref{cor:floors} be
lowered? A floor for the step $(n,n)\mapsto(n+1,n+2)$ must exceed $k$: for
$n=k$, the hypothesis $N\arrownot(k,k)^k$ holds for $N=k-1$, and a
colouring for $2^{k-1}\arrownot(k+1,k+2)^{k+1}$ would give every
$(k+1)$-set the second colour, so that every $(k+2)$-set would be
monochromatic, and such sets exist as $2^{k-1}\ge k+2$. Is there a constant
$c$ such that $n\ge k+c$ suffices for every $k\ge5$?
\end{enumerate}

\section{Formalization}\label{sec:formal}

\paragraph{Setting.} The formal statements quantify over a type $X$ with a
linear order and finitely many elements (the classes \texttt{LinearOrder}
and \texttt{Fintype}), over a type $C$ of colours, with decidable equality
wherever colours are compared, and over colourings
$\chi\colon\texttt{Finset}\,X\to C$ of all finite subsets of $X$. The points
of the cube are the functions $X\to\texttt{Bool}$, and a colouring of the
cube is a function on \texttt{Finset}\,$(X\to\texttt{Bool})$. Avoidance is
the predicate \texttt{Solon.NoMono}~$c\ t\ k\ i$ of the file
\texttt{Defs.lean}: every $k$-element set contains a $t$-element subset $A$
with $c(A)\ne i$. So ``$\chi$ avoids $s_i$ in colour $i$ at uniformity $k$''
reads \texttt{NoMono}~$\chi\ k\ s_i\ i$, and each result has the form: for
every $\chi$ satisfying the hypotheses there is a $\psi$ satisfying the
conclusion. Each proof constructs $\psi$ explicitly: as the caterpillar
colouring with the rule stated at the start of the corresponding proof in
Sections~\ref{sec:proofs} and~\ref{sec:proofsD}, or, for
Proposition~\ref{prop:two}, as the colouring $\psi$ of
Section~\ref{sec:unif4}. Theorems~B(i), D(iii), D(iv),
Remark~\ref{rem:k3} and Proposition~\ref{prop:two} are stated for
colourings with values in $\mathrm{Fin}\,2$, with $0$ in the role of $a$
(in Remark~\ref{rem:k3}, of the colour of size $s$; in
Proposition~\ref{prop:two}, of the colour of sizes $s$ and $s'$).

\paragraph{From the formal statements to the arrows.} To obtain ``if
$N\arrownot(s_i)^k$, then $2^N\arrownot(s'_i)^{k+1}$'', take
$X=\{1,\dots,N\}$ with its usual order, extend a colouring of
$\binom{[N]}{k}$ arbitrarily to all subsets, and transport $\psi$ along a
bijection between $\{0,1\}^X$ and a set of $2^N$ elements. This translation
is routine and is not formalized; nor are the corollaries,
Remark~\ref{rem:Div}, and the consequences of
Section~\ref{sec:consequences} other than Proposition~\ref{prop:two}; the
colourings of Section~\ref{sec:colourings} are checked by computer.

\paragraph{Definitions.} Each file contains its own copies of the
definitions it uses: the top split and its sides, balanced sets,
caterpillars, the level set, the rank and near-caterpillars. In thirteen of
the eighteen files, a caterpillar is defined as a set none of whose
$4$-subsets is balanced, the characterisation of Lemma~\ref{lem:cat}(a)
\cite[Observation~2.2]{JKSY}. In
\lean{near_caterpillar_stepping_up_from_five},
\lean{stepping_up_one_fallback_all_palettes} and
\lean{caterpillar_palette_all_uniformities} the same condition is written
with four points, and in \lean{stepping_up_caterpillar} the colouring tests
whether a $4$-set is balanced at its top split. The level set of $A$ is
defined as the set of $x\in X$ at which two points of $A$ differ while
agreeing above $x$, which is $\lev(A)$; it is named \texttt{levels}, except
in \lean{near_caterpillar_stepping_up_from_five} (\texttt{delta}),
\lean{caterpillar_palette_all_uniformities} (\texttt{suDelta}) and
\lean{stepping_up_caterpillar} (\texttt{ctDelta}). The rank of a set is the
size of a largest caterpillar contained in it. The file of
\lean{stepping_up_two_colourings} does not define caterpillars: it defines
the order of Remark~\ref{rem:delta} through the splitting index and colours
a $4$-set by its $\delta$'s.

\begin{table}[t]
\centering\small
\begin{tabular}{@{}ll@{}}
\toprule
result & Lean theorem (file \texttt{Proofs/}\emph{name}\texttt{.lean})\\
\midrule
Theorem A & \lean{stepping_up_four_to_five_additive_palette}\\
Theorem B(i) & \lean{parity_stepping_up_from_five}\\
Theorem B(ii) & \lean{near_caterpillar_stepping_up_from_five}\\
Theorem B(iii) & \lean{split_window_stepping_up}\\
Theorem B(iv) & \lean{tri_fallback_stepping_up}\\
Theorem C & \lean{six_uniform_small_threshold_step}\\
Remark~\ref{rem:mixed} & \lean{six_uniform_mixed_small_threshold_step}\\
Theorem D(i) & \lean{rank_gap_stepping_up_sharp_red}\\
Theorem D(ii) & \lean{odd_split_stepping_up_sharp}\\
Theorem D(ii) with $2s_b+k+1$ & \lean{odd_split_stepping_up}\\
Remark~\ref{rem:Diisharp} & \lean{odd_split_sharpness_example}\\
Theorem D(iii) & \lean{six_uniform_sharp_thin_split}\\
Theorem D(iv), first part & \lean{seven_uniform_nine_step}\\
Theorem D(iv), second part & \lean{seven_uniform_eleven_step}\\
Remark~\ref{rem:k3} & \lean{stepping_up_caterpillar}\\
Remark~\ref{rem:fallback} & \lean{caterpillar_palette_all_uniformities}\\
Remark~\ref{rem:fallback}, variant & \lean{stepping_up_one_fallback_all_palettes}\\
Proposition~\ref{prop:two} & \lean{stepping_up_two_colourings}\\
\bottomrule
\end{tabular}
\caption[The formal theorems]{The formal theorems. Each file imports only \texttt{Proofs/Defs.lean}.
The theorem of Remark~\ref{rem:mixed} implies Theorem~C,
\lean{caterpillar_palette_all_uniformities} implies
\lean{stepping_up_one_fallback_all_palettes}, and
\lean{odd_split_stepping_up_sharp} implies \lean{odd_split_stepping_up}
(take $h=0$; avoidance is monotone in the size); both members of each pair
are included.}
\label{tab:formal}
\end{table}

\paragraph{Files, versions and axioms.} Table~\ref{tab:formal} lists the
theorems and their files. Every theorem file imports only
\texttt{Defs.lean}, which imports Mathlib, and no theorem file imports
another; as the files repeat auxiliary definitions under the same names,
they are not meant to be imported together. The folder builds as a whole:
with Lean~4.35.0 (commit \texttt{eb6cafb}) and Mathlib at the tag
\texttt{v4.35.0}, as pinned by its files \texttt{lean-toolchain},
\texttt{lakefile.toml} and \texttt{lake-manifest.json}, the command
\texttt{lake build} completes without errors. For each of the eighteen
theorems, \texttt{\#print axioms} reports exactly the three standard axioms
\texttt{propext}, \texttt{Classical.choice} and \texttt{Quot.sound}. The
file \texttt{README.md} of the ancillary files explains how to build them
with \texttt{lake}.

\paragraph{What is claimed.} We claim the formal statements. The proofs in
Sections~\ref{sec:lemmas}--\ref{sec:proofsD} and of
Proposition~\ref{prop:two} are written for the reader;
where one is organised differently from the formal proof, the formal proof
is the reference.

\section{Related work}\label{sec:related}

\paragraph{Stepping-up.} The method goes back to Erd\H{o}s, Hajnal and
Rado; Mubayi and Suk \cite[p.~3]{MS16} trace it to \cite[Lemma~6]{EHR65},
and note that the lower bound of \cite[Theorem~9]{EH72} is incorrect for
$k\ge4$ in their indexing. Accounts are in~\cite{EHMR84}
and~\cite[\S4.7]{GRS90}. Conlon, Fox
and Sudakov~\cite{CFS13} replaced the increase $n\mapsto2n+k-4$ by additive
constants; their colourings give the input colour to tuples whose
$\delta$-sequence is monotone and colour the other tuples by the positions
and types of their local extrema. Their Theorem~4 and Lemma~1 are the
palette-fixed steps with which we compare. With the palette fixed, the
transfers at exactly $k+1$ are those of Mubayi and Suk
\cite[Lemma~2.5]{MS15b}, \cite[Lemma~2.1]{MS17} and
\cite[Theorem~7]{MS16}; their colourings also give the input colour to
monotone tuples, and in~\cite{MS17,MS16} the first colour also to zig-zag
tuples. He, Nie, Wigderson and Yu \cite[Section~2]{HNWY} describe the step
by binary trees and allow different input hypergraphs for the tuples whose
$\delta$'s increase and for those whose $\delta$'s decrease
\cite[Definition~2.6]{HNWY}; Proposition~\ref{prop:two} bounds both colours
of this construction from triples to $4$-sets. Fan, Hu, Lin and Lu~\cite{FHLL} prove stepping-up statements for
Erd\H{o}s--Rogers and Erd\H{o}s--Hajnal functions, and Mubayi, Suk and Zhu
\cite[Section~3]{MSZ} state, without proof, a step from uniformity $4$ to
$5$ for the Erd\H{o}s--Hajnal function that takes the second size from $n$
to $4n^2$; these hypotheses are not Ramsey hypotheses, so they do not apply
to the arbitrary input colourings considered here. In its Ramsey case, the
step quoted as \cite[Theorem~2.1]{MSZ} is \cite[Theorem~7]{MS16}, with which
we compare. The survey of Mubayi and Suk~\cite{MSsurvey} describes the lemma
of Erd\H{o}s and Hajnal and the variants of~\cite{MS17,MS16} only through
their tower-type consequences; it states no additive constants.
Mubayi and Suk \cite[Theorem~1.4]{MS15a} trade colours for
uniformity on the same ground set, without an exponential.

\paragraph{Adding colours.} When the palette may grow, every size can grow
by one: by \cite[Lemma~24.1]{EHMR84} and by the argument of~\cite{AGLM}, in
the forms quoted in \cite[(9) and (10)]{JKSY}, and by
\cite[Theorem~1.2]{JKSY}, with one to three new colours. These steps and
ours do not imply each other. Merging new colours into old ones is not
free: in the validity argument of \cite[p.~7]{JKSY}, some $(k+2)$-sets
that are not caterpillars are told apart only by an original colour and a
new colour, and a merge removes that difference. In Theorem~D(ii), for
example, the merge at odd $k$ moves the size for $b$ from $s_b+1$ to
$2s_b+k-2\lceil\log_2(k+1)\rceil$, which is sharp for the merged colouring
(Remark~\ref{rem:Diisharp}). Conversely, our steps pay $+2$ on one colour,
which theirs never do.

\paragraph{Caterpillars.} Caterpillars and the caterpillar rule are due to
Jartoux, Keller, Smorodinsky and Yuditsky \cite[pp.~5--7]{JKSY}, and so are
Lemmas~\ref{lem:levels}--\ref{lem:other}, or they are immediate from their
observations. They note that the thin sets of~\cite{EHMR84,AGLM} are
special caterpillars \cite[p.~5]{JKSY}. Their
colouring of the other sets by type already sends some types to the
original colours $0$ and $1$ \cite[p.~7]{JKSY}; ours send all of
them to original colours, at the price of $+2$ on one colour or of a size
floor. The rules of Theorems~A, B(iii), B(iv), D(ii) and D(iii), which look
at the sides of the top split, are close to their type rule, which looks at
the sides of the first split with at least two points on each side. At odd
$k$, their colouring gives the original colour $0$ exactly to the sets of
type $(p,q)$ with $p+q=k+1$ and $p$ odd, which are the odd-split sets of
Section~\ref{sec:proofDii}; so, with $a$ and $b$ in the roles of $0$ and
$1$ and the new colours merged into $b$, it is the colouring of
Theorem~D(ii). At $k=3$ and $k=4$ all non-caterpillars receive new colours,
and merging these into one colour gives the colourings of
Remark~\ref{rem:k3} and, at $k=4$, of Remark~\ref{rem:fallback}. The
colourings of Theorems~A--C and of Theorems~D(i), D(iii) and D(iv) are not
merges of theirs, since each gives different colours to two sets of the
same type: under Theorem~A, the two $5$-sets of Section~\ref{sec:intro};
under the others, two sets whose top splits have two points on the same
side and, on the other side, a caterpillar in one set and a
near-caterpillar that is not a caterpillar in the other.
Near-caterpillars, the parity of the gap and the
rank do not occur as colour classes in the papers we read; the nearest is a
step in a proof, \cite[Observation~2.5(2)]{JKSY}: a set of type $(2,q)$ has
a subset with one point fewer that is a caterpillar or of smaller type.
After~\cite{JKSY}, the constructions of Du, Hu, Liu and Wang~\cite{DHLW45}
and of Fan, Li, Lin and Ning~\cite{FLLN} for $r_4(5,n)$ give the first
colour only to caterpillar $4$-sets; they are specific constructions, not
lemmas.

\paragraph{Ranges below the floors.} Below their floors, some cases of our
statements follow from published lemmas. At odd $k$,
\cite[Theorem~4(2)]{CFS13} gives $+2$ on two colours of one's choice and
$+1$ on the others. With the $+2$ on $a$ and $b$, it implies a case of
Theorems~B(i)--B(iv) exactly when the floor on $a$ is active, that is, when
$s_a\le2k-1$, $s_a\le2^{k-2}-1$, $s_a\le4k-2w-11$ or $s_a\le2k-3$
respectively; for Theorem~B(ii) this is the whole range below its floor.
With the $+2$ on $b$ and $c$, it also implies the cases of Theorem~B(iv)
with $s_c\le2k-5$. At even $k$, \cite[Theorem~4(1)]{CFS13} implies
Theorem~B(i) when $s_a,s_b\le2k-2$ and Theorem~B(iii) when
$s_a\le4k-2w-12$ and $s_b\le k+w-4$, and \cite[Theorem~4(3)]{CFS13}
implies Theorem~B(iv) when $s_a\le2k-3$ and $s_c\le2k-5$. In the ranges of
Table~\ref{tab:main}, where no floor is active, \cite[Theorem~4]{CFS13}
implies none of our steps. Linear prices give further cases. With two
colours,
\cite[Lemma~2.1]{MS17} gives $(n_a,n_b)\mapsto(n_a+1,\,2(k+1)n_b)$ for
$n_a\ge k+1$ and $n_b\ge n_a+1$, and \cite[Theorem~7]{MS16} gives
$(k+1,n)\mapsto(k+2,\,2(k+1)n)$ for $k\ge5$. So Theorem~D(i) follows from
them whenever $2(k+1)s_b\le2^{k-3}+1$ and either $s_b\ge s_a+1$ or
$s_a=k+1$; at $s_a=s_b=k+1$ this happens from $k=12$ on. Likewise, with $b$
in the role of the colour kept at $k+1$, Theorem~B(ii) follows from them
whenever $2(k+1)s_a\le2^{k-2}+1$ and either $s_a\ge s_b+1$ or $s_b=k+1$; at
$s_a=s_b=k+1$ this happens from $k=10$ on. The price $6n$ of
\cite[Lemma~2.5]{MS15b} is smaller, but it is stated for $n$ sufficiently
large, without an explicit bound; where it applies, it implies the case
$s_a=k+1$ of Theorem~D(i) whenever $6s_b\le2^{k-3}+1$, and the case
$s_b=k+1$ of Theorem~B(ii) whenever $6s_a\le2^{k-2}+1$.

\paragraph{The diagonal near $k+1$, and explicit values.} Estimating
$r_k(k+1,k+1)$ is a problem posed by Fox at the problem session of an AIM
workshop on graph Ramsey theory, recorded as \cite[Problem~1.1]{BDHLW}.
Pudl\'ak, R\"odl and Wesley~\cite{PRW} gave the first tower-type lower
bound \cite[p.~1]{BDHLW}, and Bai, Du, Hu, Liu and Wang~\cite{BDHLW}
improved it and asked whether there is an absolute constant $c\ge0$ such
that $r_k(k+1,k+1)\ge s_3(k-c)$ for every $k\ge c+1$
\cite[Problem~4.1]{BDHLW}, where $s_3(j)$ is the largest $N$ for which the
shift graph on the $j$-subsets of $\{1,\dots,N\}$, in which
$\{x_1,\dots,x_j\}$ is joined to $\{x_2,\dots,x_{j+1}\}$ whenever
$x_1<\dots<x_{j+1}$, has a proper $3$-colouring. Both start from proper
colourings of shift graphs, as did Duffus, Lefmann and R\"odl~\cite{DLR}. The asymptotic
off-diagonal bounds of~\cite{MS15a,MS15b,MS17,DHLW-note,DHLW45,FLLN} have
unspecified constants. Explicit small values are collected in Radziszowski's
survey~\cite{DS1}; the inputs used in Section~\ref{sec:consequences} come
from~\cite{Lys26,Ozdemir} and Section~\ref{sec:colourings}.

\subsection*{Acknowledgments}
The sharper form of Theorem~D(ii), the colourings of
Section~\ref{sec:colourings} and the text of this paper were produced with
AI assistance under the author's direction. The author is responsible for
all of it; every theorem is checked in Lean and every colouring by the
accompanying programs.

\end{document}